\documentclass{article}
\usepackage[T1]{fontenc}
\usepackage[utf8]{inputenc}

\usepackage{times,dsfont,ifthen,mathrsfs,latexsym,amsfonts,color}
\usepackage{amsmath,amsthm,makeidx,fontenc,amssymb,bm,graphicx,psfrag,listings,curves,extarrows,enumitem}
\usepackage[
linktocpage=true,colorlinks,citecolor=magenta,linkcolor=blue,urlcolor=magenta]{hyperref}

\usepackage{cite}
\usepackage{geometry}
\usepackage{indentfirst}

\usepackage{marvosym}

\usepackage{amssymb}
\makeatletter

\newcommand{\Rmnum}[1]{\expandafter\@slowromancap\romannumeral #1@}
\makeatother

\newtheorem{Lemma}{Lemma}[part]

\newtheorem{Remark}{Remark}[part]
\newtheorem{Theorem}{Theorem}[part]

\numberwithin{Assumption}{section} \numberwithin{Corollary}{section}
\numberwithin{Definition}{section} \numberwithin{equation}{section}
\numberwithin{Example}{section} \numberwithin{Lemma}{section}
\numberwithin{Proposition}{section} \numberwithin{Remark}{section}
\numberwithin{Theorem}{section}

\newtheorem{definition}{Definition}[section]
\newtheorem{theorem}{Theorem}[section]
\newtheorem{lemma}{Lemma}[section]
\newtheorem{corollary}{Corollary}[section]

\newtheorem{remark}{Remark}[section]

\newcommand{\bt}{\begin{theorem}}
	\newcommand{\et}{\end{theorem}}
\newcommand{\bl}{\begin{lemma}}
	\newcommand{\el}{\end{lemma}}
\newcommand{\bd}{\begin{definition}}
	\newcommand{\ed}{\end{definition}}
\newcommand{\bc}{\begin{corollary}}
	\newcommand{\ec}{\end{corollary}}
\newcommand{\bp}{\begin{proof}}
	\newcommand{\ep}{\end{proof}}
\newcommand{\bx}{\begin{example}}
	\newcommand{\ex}{\end{example}}
\newcommand{\bi}{\begin{exercise}}
	\newcommand{\ei}{\end{exercise}}
\newcommand{\br}{\begin{remark}}
	\newcommand{\er}{\end{remark}}
\newcommand{\be}{\begin{equation}}
	\newcommand{\ee}{\end{equation}}
\newcommand{\bal}{\begin{align}}
	\newcommand{\bn}{\begin{enumerate}}
		\newcommand{\en}{\end{enumerate}}
	\newcommand{\ba}{\begin{align}}
		\newcommand{\ea}{\begin{align}}
			\newcommand{\bg}{\begin{align*}}
				\newcommand{\eg}{\end{align*}}
			\newcommand{\bcs}{\begin{cases}}
				\newcommand{\ecs}{\end{cases}}

			\newcommand{\R}{{\mathbb R}}
			\newcommand{\bean}{\begin{eqnarray*}}
				\newcommand{\eean}{\end{eqnarray*}}

			\def\text#1{{\rm #1}}

			\def\dis{\displaystyle}

			\setitemize{itemindent=38pt,leftmargin=0pt,itemsep=-0.4ex,listparindent=26pt,partopsep=0pt,parsep=0.5ex,topsep=-0.25ex}

			\numberwithin{equation}{section}
			
\begin{document}
				\theoremstyle{plain}

				\title{\bf The Schrödinger–Poisson Equation: Normalized Solutions and Energy Isolation
 \thanks{ 	
						E-mails: Xueqin.Peng@uibk.ac.at (X. Q. Peng),   mrizzi1988@gmail.com, matteo.rizzi@uniba.it (M. Rizzi)}}
				
				\date{}
				\author{
					{\bf    Xueqin Peng$^{\mathrm{a}}$,\; Matteo Rizzi$^{\mathrm{b}}$,\textsuperscript{\Letter} }\\
					\footnotesize \it  $^{\mathrm{a}}$ Institut für Mathematik, Universität Innsbruck, 6020 Innsbruck, Austria\\
					\footnotesize \it	$^{\mathrm{b}}$ Dipartimento di Matematica, Universit\'{a} degli studi di Bari Aldo Moro, via Orabona 4, 70126 Bari, Italy
				}

				\maketitle
				\begin{center}
					\begin{minipage}{130mm}
						\begin{center}{\bf Abstract }\end{center}
						
				In this paper, we establish a new method to study the existence of normalized solutions to the Schr\"odinger--Poisson equation with mass constraint
\begin{equation*}
\begin{cases}
-\Delta u+V(x)u+\lambda u+\left(|x|^{-1}\ast|u|^2\right)u=|u|^{p-2}u & \text{in~ } ~\mathbb{R}^{3},\tag{$\mathcal{P}$}\\[2pt]
u>0,\quad \displaystyle\int_{\mathbb{R}^{3}}u^2\,dx=a^2,
\end{cases}
\end{equation*}
where $p\in(\frac{10}{3},6)$, $a>0$, the potential satisfies $V\ge 0$ and $V(x)\to 0$ as $|x|\to\infty$, and $\lambda$ arises as a Lagrange multiplier. 
The presence of  \(V\) complicates the use of the usual
\(L^2\)-preserving scaling arguments, so that the classical mountain-pass
approach is not directly applicable. In our previous work \cite{PR},
the existence of normalized solutions was established by a bounded-domain
approximation scheme under relatively strong regularity assumptions on \(V\).
In the present paper, we relax these assumptions and prove existence by
means of a linking approach. The main difficulty  lies in establishing  the compactness of Palais--Smale sequences, since
the limit problem, obtained by setting \(V=0\), does not have a unique
solution. We first  prove that,
for sufficiently small masses, its normalized ground-state energy is not an
accumulation point of constrained critical values. For \(p\in(4,6)\),
this energy-gap property helps rule out vanishing, while a positive lower
bound for the Lagrange multiplier and energy estimates allow us to exclude
bubbling. For radial potentials, we obtain radial normalized solutions
throughout the range \(p\in(\frac{10}{3},6)\).

						
						
						\vskip0.23in
						
					\end{minipage}
				\end{center}

\section{ Introduction }
\setcounter{equation}{0}
\setcounter{Assumption}{0} \setcounter{Theorem}{0}
\setcounter{Proposition}{0} \setcounter{Corollary}{0}
\setcounter{Lemma}{0}\setcounter{Remark}{0}
\par

\indent\indent
Consider the following time-dependent Schr\"{o}dinger-Poisson equation
\begin{equation}\label{eq1.1}
i\partial_t\psi+\Delta\psi-(|x|^{-1}\ast |\psi|^2)\psi+g(\psi)=0~\text{in}~\mathbb{R}\times\mathbb{R}^{3},
\end{equation}
where the function $\psi=\psi(t,x):\mathbb{R}^+\times \mathbb{R}^3\rightarrow\mathbb{C}$ is complex valued and $g$ is real valued. This class of Schr\"{o}dinger-type equations with a repulsive nonlocal Coulomb potential is obtained as an approximation of the Hartree-Fock equation which is used to describe a quantum mechanical system of many particles, see \cite{L1977,L1987,M2001} for more physical background.
\vskip 0.1in

A stationary wave of (\ref{eq1.1}) is a solution of the form $\psi(t,x)=e^{i\lambda t}u(x)$, where $\lambda\in \mathbb{R}$ denotes the frequency. It is well-known that $e^{i\lambda t}u(x)$ solves (\ref{eq1.1}) if and only if $(u,\lambda)$ is a pair of solutions of the following equation
\begin{equation}\label{eq1.2}
  -\Delta u+\lambda u+(|x|^{-1}\ast|u|^2)u=g(u).
\end{equation}
If $\lambda\in \mathbb{R}$ is fixed in (\ref{eq1.2}), this kind of problem has received many
scholars' attention, and a great part of the literature is focused on existence, nonexistence and multiplicity of solutions for (\ref{eq1.2}) or similar problems, see \cite{He2020,wang1,pj,R2006} and the references therein. In those papers, by using variational methods (\cite{Tru, Rab1, SM, m1}), the authors find solutions by looking for the critical points of the corresponding energy functional which is of class $C^1(H^1(\mathbb{R}^3),\mathbb{R})$.
\vskip 0.1in

Normalized solutions have recently gained interest in physics, so that mathematicians are lead to study solutions with prescribed $L^2$-norm, namely, solutions satisfying $||u||_2^2=a^2$ for some given $a>0$. From the physical point of view, this approach seems to be more meaningful since it offers a better insight into the dynamical properties of the stationary solutions of (\ref{eq1.2}), such as stability or instability. Compared with the fixed frequency case, the normalized problem is more difficult because the terms in the corresponding energy functional scale differently, see \cite{BJ2013,BS2011,B2011,JL2013} for explicit description. Now we recall some known results in this direction. In \cite{B2011}, Bellazzini and Siciliano considered the following problem
\begin{equation}\label{eq1.3}
\begin{cases}
-\Delta u+\lambda u+(|x|^{-1}\ast|u|^2)u=|u|^{p-2}u~&\text{in}\quad\mathbb{R}^{3},\\
\dis u>0,\int_{\mathbb{R}^3}u^2dx=a^2
\end{cases}
\end{equation}
for $p\in(2,3)$ and proved the existence of normalized solutions for $a>0$ small. After that, in \cite{BS2011}, they considered $p\in(3,\frac{10}{3})$ and proved that (\ref{eq1.3}) admits normalized solutions if $a>0$ is large enough. Later, in \cite{JL2013}, Jeanjean and Luo proved the existence of a threshold value of $a>0$ which separates existence and nonexistence of normalized solutions of (\ref{eq1.3}). It is noteworthy that for $2<p<\frac{10}{3}$, that is in the $L^2$-subcritical case, one can obtain normalized solutions by considering the minimization problem
  \begin{equation*}
    \alpha(c):=\inf_{u\in S_a}I(u),
  \end{equation*}
where
 \begin{equation}\label{eq1.6}
S_a=\{u\in H^1(\mathbb{R}^3):~||u||_2^2=a^2\},
 \end{equation}
 and $I(u)$ is the energy functional corresponding to (\ref{eq1.3}) defined by
  \begin{equation*}
   I(u)=\frac{1}{2}\int_{\mathbb{R}^3}|\nabla u|^2dx+\frac{1}{4}\int_{\mathbb{R}^3}\int_{\mathbb{R}^3}\frac{|u(x)|^2|u(y)|^2}{|x-y|}dxdy
    -\frac{1}{p}\int_{\mathbb{R}^3}|u|^pdx.
  \end{equation*}
  However, for the $L^2$-supercritical case, i.e. for $\frac{10}{3}<p<6$, the functional $I$ is no more bounded from below on $S_a$ and the minimization method fails. For a quite long time, \cite{BJ2013} was the only paper handling with existence of normalized solutions for $\frac{10}{3}<p<6$. The main difficulty is to prove boundedness of constrained Palais-Smale sequences. 
In \cite{BJ2013}, by applying a mountain-pass argument on the Pohozaev manifold, the authors obtained normalized solutions (which can be considered as ground states) to (\ref{eq1.3}) if $a>0$ is sufficiently small. Indeed, the smallness of $a>0$ is crucial in proving the positiveness of the Lagrange multiplier $\lambda$. As stated in \cite{BJ2013}, since $I(u)$ is coercive on the Pohozaev manifold, it is easy to prove boundedness of minimizing sequences, however it looks difficult to prove compactness. Therefore, the minimization method is not suitable to deal with this type of problem. Later, Luo \cite{L} proved existence of multiple normalized solutions by using the Fountain Theorem established by Bartsch and De Valeriola \cite{B2013}. After that, Chen \cite{CST} et al. generalized the results to more general nonlinearities. Very recently, Jeanjean and Le in \cite{JL2021} investigated the following Schr\"{o}dinger-Poisson-Slater equation
  \begin{equation}\label{eq1.4}
    -\Delta u+\lambda u-\gamma (|x|^{-1}\ast |u|^2)u-b|u|^{p-2}u=0~\text{in}~\mathbb{R}^3,
  \end{equation}
with $p\in(\frac{10}{3},6]$, $\gamma,b\in\mathbb{R}$ and $||u||_2^2=a$ for some given $a>0$. They obtained existence and nonexistence results in the cases $(\gamma<0,b<0)$, $(\gamma>0,b>0)$ and $(\gamma>0,b<0)$. In particular, for the case $\gamma>0,b>0$, they obtained two normalized solutions, one being a local minimizer and the other one being a mountain pass type solution for $a>0$ small.
\vskip 0.1in

Note that the above-mentioned papers are devoted to the autonomous Schr\"{o}dinger-Poisson equation, that is the case $V\equiv 0$. The autonomous problem is amenable to \(L^2\)-preserving scaling, which yields a Pohozaev identity and helps construct bounded Palais–Smale sequences . However, translation invariance may lead to a loss of compactness, so nonvanishing and convergence must still be established, typically up to translations.
Up to our knowledge, only a few papers deal with non-autonomous case, i.e., $V(x)\neq 0$, so that we are lead to consider the following problem
 \begin{equation}\label{p}
\begin{cases}
-\Delta u+V(x)u+\lambda u+(|x|^{-1}\ast|u|^2)u=|u|^{p-2}u&\text{in}\quad\mathbb{R}^{3}\quad \tag{$\mathcal{P}$}\\
u>0,~\dis \int_{\mathbb{R}^{3}}u^2dx=a^2>0,
\end{cases}
\end{equation}
where $V(x)\geq 0$ is a fixed potential, $\frac{10}{3}<p<6$ and $\lambda$ is a Lagrange multiplier. It is well-known that searching normalized solutions of (\ref{p}) is equivalent to looking for critical points of the functional
 \begin{equation}\label{eq1.5}
   J_{V}(u)=\frac{1}{2}\int_{\mathbb{R}^3}|\nabla u|^2dx+\frac{1}{2}\int_{\mathbb{R}^3}V(x)u^2dx+\frac{1}{4}B(u)
    -\frac{1}{p}\int_{\mathbb{R}^3}|u|^pdx
 \end{equation}
on the constraint
 \begin{equation*}
   S_a:=\{u\in H^1(\mathbb{R}^3):~||u||_2^2=a^2\},
 \end{equation*}
where
\begin{center}
$\dis B(u)=\int_{\mathbb{R}^3}\int_{\mathbb{R}^3}\frac{|u(x)|^2|u(y)|^2}{|x-y|}dxdy.$
\end{center}
The presence of the potential \(V(x)\) makes the classical mountain-pass approach difficult to apply, particularly when establishing the boundedness of Palais–Smale sequences. Moreover, the nonlocal term introduces additional challenges in the compactness analysis, making the problem more delicate.
\vskip 0.1in

To formulate our main theorems, we first recall some known results. For the limit equation
\begin{equation}\label{eq1.7}
\begin{cases}
-\Delta u+\lambda u+(|x|^{-1}\ast|u|^2)u=|u|^{p-2}u~&\text{in}\quad\mathbb{R}^{3},\tag{$\mathcal{P}_{\infty}$}\\
\dis u>0,\int_{\mathbb{R}^3}u^2dx=a^2>0,
\end{cases}
\end{equation}
the existence of normalized solutions is known, at least for $a>0$ small enough. Such solutions are the critical points of
\begin{equation*}
J_{\infty}(u):=I(u)=\frac{1}{2}\int_{\mathbb{R}^3}|\nabla u|^2dx+\frac{1}{4}B(u)
    -\frac{1}{p}\int_{\mathbb{R}^3}|u|^pdx
\end{equation*}
constrained to $S_a$. 
\begin{Theorem}\label{th1}(\cite{BJ2013})
Assume that $p\in(\frac{10}{3},6)$, then there exists $a_0>0$ such that for any $a\in(0,a_0)$, there exists a solution $( u_a,\lambda_{a})\in H^1(\mathbb{R}^3)\times \mathbb{R}^+$ of (\ref{eq1.7}) with $||u_a||_2=a$ and $J_{\infty}(u_a)=m_a$, where
\begin{equation*}
  m_a=\inf_{g\in \mathcal{G}_a}\max_{t\in[0,1]}J_{\infty}(g(t))
\end{equation*}
\begin{equation*}
 \mathcal{G}_a=\{g\in C([0,1],S_a):g(0)\in A_{K_c},J_{\infty}(g(1))<0\}
\end{equation*}
and $A_{K_c}=\{u\in S_a:||\nabla u||_2^2\leq K_c\}$, for some constant $K_c>0$ small enough.
\end{Theorem}
\begin{Remark}\label{rem1.1}
In \cite{BJ2013}, in order to obtain
a bounded Palais-Smale sequence, the authors introduced an auxiliary functional
\begin{equation}\label{eq1.9}
  F(u):= \int_{\mathbb{R}^3}|\nabla u|^2dx+\frac{1}{4}B(u)
    -\frac{3(p-2)}{2p}\int_{\mathbb{R}^3}|u|^pdx.
\end{equation}
Being $F$ is the linear combination of the Nehari and the Pohozaev constraints, $F$ vanishes on solutions of (\ref{eq1.7}). Introducing the scaling
\begin{equation}\notag
u^t(x):=t^{\frac{3}{2}}u(tx),\text{ for}\,t>0,\,u\in S_a,
\end{equation}
we can see that $u^t\in S_a$, since the $L^2$-norm is preserved. Differentiating in $t$ we get
 \begin{equation*}
   \frac{\partial}{\partial t}J_{\infty}(u^t)=\frac{1}{t}F(u^t).
 \end{equation*}
 Setting
 \begin{equation*}
   \mathcal{V}(a):=\{u\in S_a:~F(u)=0\},
 \end{equation*}
they can prove that
 \begin{equation}\label{e2.2}
   m_a=\inf_{u\in \mathcal{V}(a)}J_{\infty}(u).
 \end{equation}
 Moreover, they also proved the map $ a\rightarrow m_a$ is continuous at each $a>0$ and nonincreasing in $a$.
\end{Remark}
\vskip 0.1in

For each \(a\in(0,a_0)\), let
\begin{equation}\label{D}
\mathcal D_a
:=
\left\{
u\in S_a:
\nabla_{S_a}J_\infty(u)=0
\right\}
\end{equation}
denote the set of normalized solutions of \eqref{eq1.7}. Clearly, $u_a\in\mathcal D_a$.
Set
\begin{equation}\label{K}
\mathcal K_a
:=
\left\{
u\in\mathcal D_a:
J_\infty(u)=m_a
\right\}.
\end{equation}

\vskip 0.1in

It is worth stressing that the structure of the critical value set of $J_\infty|{S_a}$ is far from trivial. Indeed, Luo \cite{LTJ} proved that, for every $a \in (0, a_0)$, problem $(P_\infty)$ admits an unbounded sequence of distinct pairs of radial solutions $(u_n, \lambda_n)$ with $||u_n||_2 = a$. In particular, the set $D_a$ of normalized solutions is infinite and the set of critical values of $J_\infty|_{S_a}$ is unbounded. In this situation, it is a priori conceivable that critical values accumulate at the ground state level $m_a$, which would make it impossible to separate ground-state bubbles from other limit profiles in the compactness analysis.
\vskip 0.1in

This stands in sharp contrast with the local Schr\"{o}dinger case studied in \cite{bm}: there, the limit equation $-\Delta u + \lambda u = |u|^{p-2}u$ admits a unique positive solution (up to translations) for each $\lambda > 0$, so the set of possible limit profiles is completely classified, and nonvanishing of weak limits of Palais–Smale sequences follows directly. For the Schr\"{o}dinger–Poisson limit problem $(P_\infty)$, no such classification is available, and the strategy of \cite{bm} breaks down at this precise point. Our first main result shows that, despite the abundance of solutions, the ground state level is nevertheless isolated in the set of critical values.
\begin{Theorem}\label{thm2}
 There exists \(a_*>0\) such that, for every \(a\in(0,a_*)\),  $m_a$ is not an accumulation point  of the critical values
of $J_\infty|_{S_a}$. 
\end{Theorem}
\begin{Remark}

 Theorem \ref{thm2} is a new result for the autonomous problem $(P_\infty)$ and is of independent interest. it implies the
following energy-gap condition:
\[
\delta_a
:=
\inf\left\{
J_\infty(u)-m_a:\ 
u\in\mathcal D_a\setminus \mathcal{K}_a
\right\}
>0.
\] We emphasize that this gap condition plays, in our compactness analysis, exactly the role that uniqueness of the limit profile plays in \cite{bm}: whenever a Palais–Smale sequence splits into bubbles solving $(P_\infty)$, the gap $\delta_a$ allows us to distinguish ground-state bubbles (at level $m_a$) from all other solutions (at level $\geq m_a + \delta_a$), without any classification of the full solution set. In view of Luo's multiplicity result \cite{LTJ}, such a classification is in fact out of reach, which shows that some substitute for uniqueness is genuinely needed.
\end{Remark}

\vskip 0.1in

\color{black}By Theorem \ref{th1}, we know that $(u_{a},\lambda_a)\in S_a\times \mathbb{R}^+$ satisfy
\begin{equation}\label{eq1.8}
\begin{cases}
-\Delta u_a+\lambda_a u_a+(|x|^{-1}\ast|u_a|^2)u_a=|u_a|^{p-2}u_a&\text{in}\quad \mathbb{R}^{3},\\
u_a>0,\dis \int_{\mathbb{R}^3}u_a^2dx=a^2.
\end{cases}
\end{equation}

First of all, we consider the case $V(x)\geq0$. Let
\begin{equation}\label{eta}
0<\eta< 4(p-4)\, \text{ if}\,4<p\le \frac{22}{5}\,\text{ or}\,\eta:=6-p\,\text{ if}\,\frac{22}{5}<p<6.
\end{equation}
In order to get existence of a solution $(u,\lambda)$ to (\ref{p}), we need some assumptions about the potential $V$. For instance, we can assume either that 
\vskip 0.1in
\noindent $(V_1)$ $V(x)\geq 0$, $\lim\limits_{|x|\rightarrow\infty}V(x)=0$, $V$ and the map $W:x\mapsto V(x)|x|$ are in $L^{\infty}(\mathbb{R}^3)$.\\
$(V_2)$
\[0<||V||_{\infty}<\min \{\frac{2\theta m_a}{a^2},\frac{2\delta_a}{a^2}, c^*\frac{m_a^{\frac{4(3-p)}{6-p}}}
{a^{\frac{ 6(3p-8)}{3p-10}}}\}, \]
where $\theta:=\min\left\{\frac{8p-32-\eta}{6(p-2)},1\right\}>0$ and $c^*>0$ is defined in \eqref{cp}.
\vskip 0.1in
\noindent $(V_3)$ $$||W||_{\infty}<\frac{m_a^{\frac{1}{2}}}{a} \eta\left(8(p-2)\frac{\eta+2(p-2)^2(1+\theta)}{3p-10}\right)^{-\frac{1}{2}},$$
or, in the above notations\\

\noindent$(V_4)$ $V(x)\geq 0$, $V\in L^{3/2}(\mathbb{R}^3)$ and $W\in L^{3}(\mathbb{R}^3)$.
~\\

\noindent$(V_5)$ $$3(p-2)\frac{\theta+1}{\theta}S^{-1}||V||_{3/2}+4\left(1+\frac{3(p-2)^2(1+\theta)}{\eta}\right)S^{-\frac{1}{2}}||W||_3<3p-10.$$\\
$(V_6)$ $$||V||_{3/2}\le\frac{{3(p-2)}}{2(3p-8)}((1+\theta)^{\frac{3p-10}{3(p-2)}}-1).$$
\vskip 0.1in

For the sake of completeness, we recall that $S^{-1/2}$ is the Aubin-Talenti constant \cite{A,T}, that is the best constant in the embedding $H^1(\mathbb{R}^3)\hookrightarrow L^6(\mathbb{R}^3)$ given by $$S:=\inf_{u\in D^{1,2}(\mathbb{R}^3)\setminus\{0\}}\frac{||\nabla u||_2^2}{||u||_6^2}=3\pi\left(\frac{\Gamma(3)}{\Gamma(3/2)}\right)^{-2/3}$$
and $\Gamma$ is the $\Gamma$-function.   We note that  the assumptions
$(V_4)-(V_6)$  allow that the potential $V$ has poles, which is important for physical reasons. 
Fix $a>0$ and $\eta$ as in \eqref{eta}. A nonradial potential 
satisfying $(V_1)$--$(V_3)$ is given by
\[
V_\varepsilon(x)=\varepsilon\, e^{-|x-x_0|^2},\qquad x_0\neq 0,
\]
for $\varepsilon>0$ sufficiently small, since $\|V_\varepsilon\|_\infty$ 
and $\|W\|_\infty$ are of order $\varepsilon$. A radial potential with a 
pole at the origin satisfying $(V_4)$--$(V_6)$ is
\[
V_\varepsilon(x)=\varepsilon\,\chi(x)\,|x|^{-\alpha},\qquad 0<\alpha<2,
\]
where $\chi$ is a smooth, radial, compactly supported cutoff function 
with $\chi\equiv 1$ near the origin, again for $\varepsilon>0$ small. 
Indeed, $V_\varepsilon\in L^{3/2}(\mathbb{R}^3)$ and 
$W\in L^{3}(\mathbb{R}^3)$ precisely because $\alpha<2$. In particular, 
the choice $\alpha=1$ shows that truncated Coulomb-type singularities 
are admissible. 

\vskip 0.1in

We have the following results.
\begin{Theorem}\label{thm1.1} Assume that $4<p<6$ and $(V_1)-(V_3)$ hold. Then there exists $a^*>0$ small such that for any $a\in(0,a^*)$, (\ref{p}) possesses a solution $(u,\lambda)\in H^1(\mathbb{R}^3)\times \mathbb{R}^+$.
\end{Theorem}
\begin{Theorem}\label{th1.1} Assume that $4<p<6$ and  $(V_4)-(V_6)$ hold. Then there exists $a^*>0$ small such that for any $a\in(0,a^*)$, (\ref{p}) possesses a solution $(u,\lambda)\in H^1(\mathbb{R}^3)\times \mathbb{R}^+$.
\end{Theorem}
\begin{remark}
Our approach to overcoming the lack of compactness differs substantially
from those in \cite{PR,bm}. In \cite{PR}, compactness is recovered through
bounded-domain approximation, using the compact embedding
\(H^1(\Omega_r)\hookrightarrow L^q(\Omega_r)\). In \cite{bm}, the argument
relies on the uniqueness of solutions to the limiting problem. In
contrast, we combine an energy isolation result with positive lower and
upper bounds on the associated Lagrange multipliers and suitable energy
estimates. We also emphasize that the assumption \(p\in(4,6)\) plays a crucial role in our proof, particularly in excluding bubbling, see Subsection \ref{sub3.4}. It would be interesting to investigate the existence of normalized
solutions in the nonradial case for \(p\in(\frac{10}{3},4]\), which
remains open within the framework considered here.
\end{remark}
We now outline the idea of the proof of Theorem~\ref{thm1.1} and \ref{th1.1}. Due to the
presence of the potential $V$, the functional is no longer invariant under
scaling, so the standard approach of applying the mountain pass theorem to
obtain a Palais--Smale sequence fails. Inspired by \cite{bm}, we instead
prove that the functional satisfies a linking geometry, which yields the
existence of a Palais--Smale sequence. Nevertheless, the nonlocal Hartree
term $\bigl(|x|^{-1}*|u|^2\bigr)u$ in \eqref{p} requires several new
arguments, both for the boundedness and for the compactness of the
Palais--Smale sequence. To present the argument more clearly, we describe
the main steps as follows.
\vskip 0.1in

\begin{itemize}
    \item First, constructing a bounded Palais--Smale sequence  is substantially more delicate in the present
    nonlocal setting; see Lemma~\ref{lem2.7}. Second, the restriction
    $a\in(0,a^*)$ arises from the need to show that the associated
    Lagrange multiplier has a positive lower bound. This positivity is
    crucial for recovering compactness of the Palais--Smale sequence.
\vskip 0.1in

    \item Another essential difficulty appears in showing that the weak
    limit of a Palais--Smale sequence does not vanish. The argument of
    \cite{bm} cannot be applied directly here, since the limit equation
    \eqref{eq1.7} does not admit a unique solution. To overcome this, we
    introduce a new approach. More precisely, we prove that the normalized
    ground state energy $m_a$ of the limit problem is not an accumulation
    point of the set of critical values of the limit functional on $S_a$.
    This fact allows us to show that the weak limit $v$ is nontrivial,
    namely $v\neq 0$.
\vskip 0.1in

    \item  Finally, to obtain a normalized solution, it remains to show
    that the weak limit $v$ belongs to $S_a$. To this end, we analyze the
    fibering maps $g_V(t)=J_{V,\lambda}(tu)$ and
    $g_\infty(t)=J_{\infty,\lambda}(tu)$. Combined with the positive
    lower bound of the Lagrange multiplier, this yields
    $\|v\|_2=a$, which completes the proof.
\end{itemize}
\vskip 0.1in

 In the radial setting, compactness of the radial Sobolev embedding provides a more direct route to strong convergence, allowing us to treat the larger range  $\frac{10}{3}<p<6$. We impose the following conditions:
\vskip 0.1in
\noindent $(V_1)'$ $V(x)\geq 0$, $\lim\limits_{|x|\rightarrow\infty}V(x)=0$, $V$ and the map $W:x\mapsto V(x)|x|$ are in $L_r^{\infty}(\mathbb{R}^3)$ and \[0<||V||_{\infty}<\frac{2\theta m_a}{a^2}.\]
$(V_4)'$ $V(x)\geq 0$, $V\in L_r^{3/2}(\mathbb{R}^3)$ and $W\in L_r^{3}(\mathbb{R}^3)$. 
\begin{Theorem}\label{thm1.5} Assume that $\frac{10}{3}<p<6$ and $(V_1)',(V_3)$ hold. Then there exists $a^*>0$ small such that for any $a\in(0,a^*)$, (\ref{p}) possesses a solution $(u,\lambda)\in H_r^1(\mathbb{R}^3)\times \mathbb{R}^+$.
\end{Theorem}
\begin{Theorem}\label{thm1.6} Assume that $\frac{10}{3}<p<6$ and  $(V_4)',(V_5),(V_6)$ hold. Then there exists $a^*>0$ small such that for any $a\in(0,a^*)$, (\ref{p}) possesses a solution $(u,\lambda)\in H_r^1(\mathbb{R}^3)\times \mathbb{R}^+$.
\end{Theorem}

\color{black}
\begin{Remark}
In order to prove existence of normalized solutions, we usually need the following Gagliardo-Nirenberg inequality \cite{L1959}: for any $p\in[2,6]$ and $N\geq2$,
\begin{equation}
  ||u||_p\leq C(N,p)||\nabla u||_2^{\rho}||u||_2^{1-\rho},
\end{equation}
where $\rho=N(\frac{1}{2}-\frac{1}{p})$. For our scope, we also need the Hardy-Littlewood-Sobolev inequality \cite{LL2001}: for $f\in L^p(\mathbb{R}^3)$, $g\in L^q(\mathbb{R}^3)$ and $0<s<N$,
\begin{equation}
  \left|\int_{\mathbb{R}^3}\int_{\mathbb{R}^3}\frac{f(x)g(y)}{|x-y|^{s}}dxdy\right|\leq C(N,s,p,q)||f||_p||g||_q,
\end{equation}
where $p,q>1,\frac{1}{p}+\frac{1}{q}+\frac{s}{N}=2.$
\end{Remark}
The paper is organized as follows. In Section \ref{sec2}, we prove
Theorem \ref{thm2}. Section \ref{sec3} is devoted to the proof of
Theorem \ref{thm1.1} under assumptions \((V_1)\)--\((V_3)\). In
Section \ref{sec4}, we prove Theorem \ref{th1.1} under assumptions
\((V_4)\)--\((V_6)\). Finally, in Section \ref{sec5}, we establish
the results for the radial case.\\

\emph{\textbf{Notations}}~
Throughout this paper, we make use of the following notations:
 \begin{itemize}
 \item $L^p(\mathbb{R}^3)$ ($p\in[2,\infty)$) is the Lebesgue space equipped with the norm
    \begin{equation*}
      ||u||_p=\left(\int_{\mathbb{R}^3}|u|^pdx\right)^{\frac{1}{p}};
  \end{equation*}
   \item $H^1(\mathbb{R}^3)$ denotes the usual Sobolev space endowed with the norm
    \begin{equation*}
      ||u||=\left(\int_{\mathbb{R}^3}(|\nabla u|^2+|u|^2)dx\right)^{\frac{1}{2}};
    \end{equation*}
    \item  $H_r^1(\R^3)=\{ u \in  H^1(\R^3) : u ~\text{is~ radial~ symmetric}\};$
   \item $D^{1,2}(\mathbb{R}^3)$ is the Banach space given by
   \begin{equation*}
     D^{1,2}(\mathbb{R}^3)=\{u\in L^6(\mathbb{R}^3):\nabla u\in L^2(\mathbb{R}^3)\};
   \end{equation*}
     \item  $D_r^{1,2}(\R^3)=\{ u \in  D^{1,2}(\mathbb{R}^3) : u ~\text{is~ radial~ symmetric}\};$
   \item $\tilde{C}$, $c_i~(i=1,2,\cdots)$ represent positive constants whose values may change from line to line;
   \item $``\rightarrow"$ and $``\rightharpoonup"$ denote the strong and weak convergence in the related function spaces, respectively;
   \item $o(1)$ denotes the quantity that tends to $0$;
   \item For any $x\in\mathbb{R}^3$ and $r>0$, $B_r(x):=\{y\in\mathbb{R}^3:|y-x|<r\}$.
 \end{itemize}

\section{Proof of Theorem \ref{thm2}}\label{sec2}
\setcounter{equation}{0}
\setcounter{Assumption}{0} \setcounter{Theorem}{0}
\setcounter{Proposition}{0} \setcounter{Corollary}{0}
\setcounter{Lemma}{0} \setcounter{Definition}{0}
\par

Before proving that \(m_a\) is not an accumulation point of the critical values of \(J_\infty|_{S_a}\), we first study the structure of the set \(\mathcal{K}_a\) of constrained ground states.

\subsection{Isolation of the constrained ground states}

In this subsection, we establish the following result.

\begin{Theorem}\label{thm2.1}
There exists \(a_*>0\) such that, for every \(a\in(0,a_*)\), the set \(\mathcal{K}_a\) of constrained ground states is locally isolated in the set \(\mathcal{D}_a\) of constrained critical points. More precisely, for every sufficiently small mass \(a\), there exists \(\tau_a>0\) such that
\[
u\in\mathcal{D}_a
\quad\text{and}\quad
\operatorname{dist}_{H^1}(u,\mathcal{K}_a)<\tau_a
\quad\Longrightarrow\quad
u\in\mathcal{K}_a .
\]
\end{Theorem}

For any $s\in \mathbb{R}$ and $u\in H^1(\mathbb{R}^3)$, we introduce the scaling
\begin{equation}
\label{def-scaling}
  s*u(x):=e^{\frac{3}{2}s}u(e^sx) 
\end{equation}
which preserves the $L^2$-norm, that is $||s*u||_2=||u||_2$ for all $s\in \mathbb{R}$ and $u\in H^1(\mathbb{R}^3)$.
One has
\[
B(s*u)=e^s B(u).
\]

\medskip

We shall use the following standard facts concerning the normalized solution of the limit nonlinear Schr\"odinger equation
\begin{equation}\label{eq:limit-NLS}
-\Delta W+\lambda_0W=W^{p-1},
\qquad
\|W\|_2=1.
\end{equation}

\begin{itemize}
\item[(K1)] There exists a unique positive radial solution \(W\) of \eqref{eq:limit-NLS}, up to translations. Moreover,
\[
\lambda_0=\|W\|_p^p-\|\nabla W\|_2^2.
\]

\item[(K2)] The linearized operator
\[
L:=-\Delta+\lambda_0-(p-1)W^{p-2}
\]
is nondegenerate in the sense that
\[
\ker L=\operatorname{span}\{\partial_1W,\partial_2W,\partial_3W\}.
\]

\item[(K3)] The function \(W\) minimizes the limit energy \(E_0\) on the limit Pohozaev manifold \(\mathcal V_0(a)\). Furthermore, every minimizing sequence is relatively compact in \(H^1(\mathbb R^3)\), up to translations, and the complete set of minimizers consists precisely of the translates of \(W\).
\end{itemize}

\vskip 0.1in

The proof of Theorem \ref{thm2.1} proceeds in five steps, which we briefly describe here for the reader's convenience.
\vskip 0.1in

\textbf{Step 1} (Rescaling and reduction to a normalized problem). Through the scaling $u(x) = c,w(\rho x)$ with $\rho = a^{\frac{2(p-2)}{10-3p}}$, $c = a\rho^{3/2}$, we transform the constrained problem on $S_a$ into an $\varepsilon$-perturbed problem on $S_1$, where $\varepsilon = a^{\frac{8(p-3)}{3p-10}} \to 0$ as $a \to 0$. The map $T_a : S_1 \to S_a$ preserves constrained critical points and minimizers, so it suffices to establish the isolation of $\mathcal{K}_\varepsilon$ inside $\mathcal{D}_\varepsilon$, uniformly for small $\varepsilon$, and $m_a=\Lambda_a k_{\epsilon}.$

\vskip 0.1in
\textbf{Step 2} (Convergence of normalized ground states). We prove that $\kappa_\varepsilon \to K_0:=E_0(W)$ as $\varepsilon \to 0$ and, using the compactness property (K3) of the limit problem, that every $v \in \mathcal{K}_\varepsilon$ converges, up to translations, to the unique positive radial solution $W$ of the limit equation; the corresponding Lagrange multipliers converge to $\lambda_0$.
\vskip 0.1in

\textbf{Step 3} (Nondegeneracy of the limit profile). Exploiting the nondegeneracy of the linearized operator $L = -\Delta + \lambda_0 - (p-1)W^{p-2}$, whose kernel is spanned by the translation modes $\partial_i W$ (property (K2)), we show that the linearization $\mathcal{M}$ of a suitably augmented map $G$ at $(W, \lambda_0, 0, 0)$ is invertible, i.e. $\ker\mathcal{M} = {0}$.
\vskip 0.1in

\textbf{Step 4} (Local uniqueness modulo translations). The implicit function theorem then yields $\varepsilon_0, \delta_1 > 0$ such that, for every $\varepsilon \in (0, \varepsilon_0)$, the equation $G(w, \lambda, \beta, \varepsilon) = 0$ admits a unique solution $(w_\varepsilon, \lambda_\varepsilon, \beta_\varepsilon)$ in a $\delta_1$-neighborhood of $(W, \lambda_0, 0)$; in particular, any solution of (2.3) close to $W$ and orthogonal to the translation modes coincides with $w_\varepsilon$. To remove the translation degeneracy, we construct a local translation slice $z : B_{r_0}(W) \to \mathbb{R}^3$ ensuring the orthogonality conditions $(w(\cdot + z(w)) - W, \partial_i W) = 0$.
\vskip 0.1in

\textbf{Step 5} (Conclusion). Given $u \in \mathcal{D}_\varepsilon$ close to some $v \in \mathcal{K}_\varepsilon$, we translate both functions into the slice; local uniqueness then forces $u = v(\cdot + z(v) - z(u)) \in \mathcal{K}_\varepsilon$, since $\mathcal{K}_\varepsilon$ is translation invariant. Returning to the original variables via $T_a$, whose operator norm depends explicitly on $a$, gives the isolation radius $\tau_a$ and completes the proof.
\color{black}
\vskip 0.1in

We are now in a position to prove Theorem \ref{thm2.1}.
\subsubsection*{Step 1. Rescaling and reduction to a normalized problem}

For \(u\in S_a\), write
\[
u(x)=c\,w(\mu x),
\qquad
w\in S_1,
\]
where
\[
\mu=a^{\frac{2(p-2)}{10-3p}},
\qquad
c=a\mu^{3/2}.
\]
Set
\[
\Lambda_a:=c^2\mu^{-1}=c^p\mu^{-3},
\qquad
\varepsilon:=c^2\mu^{-4}
=a^{\frac{8(p-3)}{3p-10}}.
\]
Since \(p>\frac{10}{3}\), we have \(\varepsilon\to0\) as \(a\to0\).
A direct computation yields
\[
J_\infty(u)=\Lambda_a E_\varepsilon(w),
\]
where
\[
E_\varepsilon(w)
=
\frac12\|\nabla w\|_2^2
+\frac{\varepsilon}{4}B(w)
-\frac1p\|w\|_p^p.
\]
The map
\[
T_a:S_1\to S_a,
\qquad
T_a(w)(x):=c\,w(\mu x),
\]
is a linear isomorphism of \(H^1(\mathbb R^3)\), with constants depending on \(a\), and it commutes with translations. Moreover, the Pohozaev functional transforms according to
\[
F(T_a w)=C_a\,P_\varepsilon(w)
\]
for a positive constant \(C_a\), where
\[
P_\varepsilon(w)
:=
\|\nabla w\|_2^2
+\frac{\varepsilon}{4}B(w)
-\frac{3(p-2)}{2p}\|w\|_p^p.
\]
Consequently, \(T_a\) maps the normalized Pohozaev manifold
\[
\mathcal V_\varepsilon
:=
\{w\in S_1:P_\varepsilon(w)=0\}
\]
onto \(\mathcal V(a)\), and it preserves constrained critical points and minimizers.
\vskip 0.1in

Define
\[
k_\varepsilon
:=
\inf_{w\in\mathcal V_\varepsilon}E_\varepsilon(w)
=
\inf_{w\in S_1}\max_{s\in\mathbb R}E_\varepsilon(s*w),
\]
and let
\[
\mathcal D^\varepsilon
:=
\left\{
w\in S_1:
w \text{ ~is~ a~ constrained ~critical ~point~ of ~}E_\varepsilon
\right\},
\]
\[
\mathcal K^\varepsilon
:=
\left\{
w\in\mathcal V_\varepsilon:
E_\varepsilon(w)=k_\varepsilon
\right\}.
\]
Then
\[
\mathcal K^\varepsilon\subset\mathcal D^\varepsilon,
\qquad
m_a=\Lambda_a k_\varepsilon.
\]
Therefore, it is enough to establish the desired local isolation property for \(\mathcal K^\varepsilon\) inside \(\mathcal D^\varepsilon\), uniformly for sufficiently small \(\varepsilon\).
\vskip 0.1in

A constrained critical point \(w\in\mathcal D^\varepsilon\) satisfies
\begin{equation}\label{eq:EL}
-\Delta w+\lambda_w w+\varepsilon\phi_w w=|w|^{p-2}w,
\qquad
\|w\|_2=1,
\end{equation}
for some Lagrange multiplier \(\lambda_w\in\mathbb R\). Testing \eqref{eq:EL} against \(w\) gives
\begin{equation}\label{eq:mult}
\lambda_w
=
\|w\|_p^p-\|\nabla w\|_2^2-\varepsilon B(w).
\end{equation}

We first prove  uniform estimates for normalized minimizers.

\begin{Lemma}\label{lem:uniform-bounds}
There exist constants \(0<c<C\) and \(c'>0\), independent of sufficiently small \(\varepsilon>0\), such that
\[
c\leq \|\nabla v\|_2\leq C,
\qquad
\|v\|_p^p\geq c',
\]
for every \(v\in\mathcal K^\varepsilon\).
\end{Lemma}

\begin{proof}
Let \(v\in\mathcal K^\varepsilon\). Since \(P_\varepsilon(v)=0\) and
\(E_\varepsilon(v)=k_\varepsilon\), we obtain
\[
\begin{aligned}
k_\varepsilon
&=
E_\varepsilon(v)
-\frac{2}{3(p-2)}P_\varepsilon(v)\\
&=
\frac{3p-10}{6(p-2)}\|\nabla v\|_2^2
+
\frac{3p-8}{12(p-2)}\varepsilon B(v).
\end{aligned}
\]
Since \(B(v)\geq0\), it follows that
\[
k_\varepsilon
\geq
\frac{3p-10}{6(p-2)}\|\nabla v\|_2^2.
\]
The boundedness of \(k_\varepsilon\) for small \(\varepsilon\) therefore yields the uniform upper bound
\[
\|\nabla v\|_2\leq C.
\]

On the other hand, from \(P_\varepsilon(v)=0\) and \(B(v)\geq0\),
\[
\|\nabla v\|_2^2
\leq
\frac{3(p-2)}{2p}\|v\|_p^p.
\]
Using the Gagliardo--Nirenberg inequality and \(\|v\|_2=1\), we obtain
\[
\|v\|_p^p
\leq
C\|\nabla v\|_2^{\frac{3(p-2)}{2}}.
\]
Hence
\[
\|\nabla v\|_2^2
\leq
C\|\nabla v\|_2^{\frac{3(p-2)}{2}}.
\]
Since \(p>\frac{10}{3}\), we have
\[
\frac{3(p-2)}{2}>2.
\]
Thus \(\|\nabla v\|_2\) is uniformly bounded away from zero:
\[
\|\nabla v\|_2\geq c>0.
\]
Finally,
\[
\|v\|_p^p
\geq
\frac{2p}{3(p-2)}\|\nabla v\|_2^2
\geq c'>0.
\]
\end{proof}

\subsubsection*{Step 2. Convergence of normalized ground states}

Let
\[
K_0:=E_0(W).
\]
We first show that
\begin{equation}\label{eq:level-convergence}
k_\varepsilon\rightarrow K_0
\qquad\text{as }\quad \varepsilon\to0.
\end{equation}

Indeed, if \(w\in\mathcal V_\varepsilon\), then \(s=0\) is the unique maximizer of
\(s\mapsto E_\varepsilon(s*w)\). Since \(B\geq0\),
\[
E_\varepsilon(w)\geq E_0(w),
\]
and hence
\[
E_\varepsilon(w)
=
\max_{s\in\mathbb R}E_\varepsilon(s*w)
\geq
\max_{s\in\mathbb R}E_0(s*w)
\geq K_0.
\]
Therefore,
\[
k_\varepsilon\geq K_0.
\]

Conversely, define
\[
f_\varepsilon(s):=E_\varepsilon(s*W).
\]
Then
\[
k_\varepsilon
\leq
\max_{s\in\mathbb R}f_\varepsilon(s).
\]
The convergence \(f_\varepsilon\to f_0\) is locally uniform in \(s\). Moreover, there exists \(s_0>0\), independent of \(\varepsilon\in(0,1]\), such that
\[
f_\varepsilon(s)<\frac{K_0}{2}
\quad\text{whenever }~|s|\geq s_0.
\]
Indeed, for \(s\to+\infty\), the negative nonlinear term
\[
-\frac1p e^{\frac{3(p-2)}{2}s}\|W\|_p^p
\]
dominates the positive gradient and Coulomb terms, whereas for \(s\to-\infty\),
\[
f_\varepsilon(s)
\leq
\frac12e^{2s}\|\nabla W\|_2^2
+\frac{\varepsilon}{4}e^s B(W)
\rightarrow0.
\]
Thus,
\[
\max_{s\in\mathbb R}f_\varepsilon(s)
=
\max_{s\in[-s,s]}f_\varepsilon(s)
\rightarrow
\max_{s\in[-s,s]}f_0(s)
=
E_0(W)
=
K_0,
\]
which proves \eqref{eq:level-convergence}.
\vskip 0.1in
We continue to prove 
\begin{Lemma}\label{lem:concentration}
As \(\varepsilon\to0\),
\[
\sup_{v\in\mathcal K^\varepsilon}
\inf_{y\in\mathbb R^3}
\|v(\cdot+y)-W\|_{H^1}
\rightarrow0.
\]
Moreover,
\[
\sup_{v\in\mathcal K^\varepsilon}
|\lambda_v-\lambda_0|
\rightarrow0.
\]
\end{Lemma}

\begin{proof}
Let \(v\in\mathcal K^\varepsilon\). Since \(P_\varepsilon(v)=0\),
\[
P_0(v)=-\frac{\varepsilon}{4}B(v).
\]
By the Hardy--Littlewood--Sobolev inequality and the uniform \(H^1\)-bounds from Lemma~\ref{lem:uniform-bounds},
\[
|P_0(v)|\leq C\varepsilon.
\]

Let \(s_v\) be the unique real number such that
\[
P_0({s_v}*v)=0.
\]
Then
\[
e^{\frac{3p-10}{2}s_v}
=
\frac{2p\|\nabla v\|_2^2}
{3(p-2)\|v\|_p^p}
=
1+\frac{P_0(v)}
{\frac{3(p-2)}{2p}\|v\|_p^p}.
\]
By Lemma~\ref{lem:uniform-bounds},
\[
\|v\|_p^p\geq c'>0,
\]
and therefore
\[
s_v=O(\varepsilon),
\]
uniformly with respect to \(v\in\mathcal K^\varepsilon\). In particular,
\[
\|{s_v}*v-v\|_{H^1}\rightarrow0
\]
uniformly for \(v\in\mathcal K^\varepsilon\).

Since \({s_v*v}\in\mathcal V_0\),
\[
\begin{aligned}
K_0
&\leq E_0(s_v*v)
=\max_{s\in\mathbb R}E_0(s*v)\\
&\leq \max_{s\in\mathbb R}E_\varepsilon(s*v)
=E_\varepsilon(v)
=k_\varepsilon.
\end{aligned}
\]
In view of \eqref{eq:level-convergence}, the sequence
\(\{s_v*v\}\) is a minimizing sequence for \(E_0\) on \(\mathcal V_0\). By property (K3), it is relatively compact in \(H^1(\mathbb R^3)\), up to translations, and its limit points are translates of \(W\). Since
\[
\|s_v*v-v\|_{H^1}\to0
\]
uniformly, the same conclusion holds for \(v\). Hence
\[
\sup_{v\in\mathcal K^\varepsilon}
\inf_{y\in\mathbb R^3}
\|v(\cdot+y)-W\|_{H^1}
\to0.
\]

Finally, \eqref{eq:mult}, the convergence above, and the fact that
\[
\varepsilon B(v)\to0
\]
uniformly on \(\mathcal K^\varepsilon\) imply
\[
\lambda_v\to\lambda_0
\]
uniformly for \(v\in\mathcal K^\varepsilon\).
\end{proof}

\subsubsection*{Step 3. Nondegeneracy of the limit profile}

We now establish the local nondegeneracy needed to apply the implicit function theorem. Define
\[
\mathcal G:
H^1(\mathbb R^3)\times\mathbb R\times\mathbb R^3\times\mathbb R
\rightarrow
H^{-1}(\mathbb R^3)\times\mathbb R\times\mathbb R^3
\]
by
\[
\mathcal G(w,\lambda,\beta,\varepsilon)
=
\left(
\begin{array}{c}
-\Delta w+\lambda w+\varepsilon\phi_w w-|w|^{p-2}w
+\displaystyle\sum_{i=1}^3\beta_i\partial_iW\\[1ex]
\|w\|_2^2-1\\[1ex]
\big(\langle w-W,\partial_iW\rangle_{L^2}\big)_{i=1}^3
\end{array}
\right).
\]
The map \(\mathcal G\) is of class \(C^1\). Indeed, by the Hardy--Littlewood--Sobolev inequality, the map
\[
w\mapsto \phi_w w
\]
is a continuous cubic map from \(H^1(\mathbb R^3)\) into \(H^{-1}(\mathbb R^3)\). Clearly,
\[
\mathcal G(W,\lambda_0,0,0)=0.
\]

\begin{Lemma}\label{lem:nondeg}
The partial differential
\[
\mathcal M
:=
D_{(w,\lambda,\beta)}
\mathcal G(W,\lambda_0,0,0)
\]
given by
\[
\mathcal M(h,\nu,\ell)
=
\left(
Lh+\nu W+\sum_{i=1}^3\ell_i\partial_iW,\
2\langle W,h\rangle,\
(\langle h,\partial_iW\rangle)_{i=1}^3
\right),
\]
is an isomorphism from
\[
H^1(\mathbb R^3)\times\mathbb R\times\mathbb R^3
\]
onto
\[
H^{-1}(\mathbb R^3)\times\mathbb R\times\mathbb R^3.
\]
\end{Lemma}

\begin{proof}
 Let
\[
\mathcal A(h,\nu,\ell)
:=
\bigl((-\Delta+\lambda_0)h,\nu,\ell\bigr).
\]
Since \(\lambda_0>0\), the operator
\[
-\Delta+\lambda_0:H^1(\mathbb R^3)\to H^{-1}(\mathbb R^3)
\]
is an isomorphism. Hence \(\mathcal A\) is an isomorphism, therefore   ker$ \mathcal{A}=0$, which implies
\[
\operatorname{ind}(\mathcal A)=0.
\]
Moreover, \(\mathcal M-\mathcal A\) is compact. Indeed, the maps involving
\(\nu W\), \(\sum_i\ell_i\partial_iW\), \(\langle W,h\rangle\), and
\(\langle h,\partial_iW\rangle\) have finite rank. In addition, since
\(W\) decays exponentially, the multiplication operator
\[
h\mapsto W^{p-2}h
\]
is compact from \(H^1(\mathbb R^3)\) into \(H^{-1}(\mathbb R^3)\).
Therefore \(\mathcal M\) is a compact perturbation of the isomorphism
\(\mathcal A\). By the stability of the Fredholm index under compact
perturbations,
\[
\mathcal M \text{~ is~ Fredholm~ and~ }
\operatorname{ind}(\mathcal M)
=
\operatorname{ind}(\mathcal A)
=
0.
\] Hence \(\mathcal M\) is Fredholm of index zero. It is therefore enough to prove that \(\ker\mathcal M=\{0\}\).
\vskip 0.1in

Let
\[
\mathcal M(h,\nu,\ell)=0.
\]
Thus $Lh+\nu W+\sum_{i=1}^3\ell_i\partial_iW=0$. Pairing this   with \(\partial_jW\), then $\langle Lh+\nu W+\sum_{i=1}^3\ell_i\partial_iW,\partial_jW\rangle=0$. Note that $L=-\Delta+\lambda_0-(p-1)W^{p-2}$ is self-adjoint,
\[
\langle Lh,\partial_jW\rangle=\langle h,L\partial_jW\rangle.
\]
Moreover, $L\partial_jW=0$ by translation invariance: differentiating
the equation $-\Delta W+\lambda_0W=W^{p-1}$ with respect to $x_j$ gives
\[
-\Delta\partial_jW+\lambda_0\partial_jW=(p-1)W^{p-2}\partial_jW,
\]
that is, $L\partial_jW=0$. Hence the first term vanishes. Note that $\langle W,\partial_jW\rangle=\int_{\R^3}\partial _j(\frac{W^2}{2})dx=0$, so 
we obtain
\[
\sum_{i=1}^3\ell_i
\langle\partial_iW,\partial_jW\rangle=0.
\]
Since \(W\) is radial, the Gram matrix is a positive multiple of the identity:
\[
\langle\partial_iW,\partial_jW\rangle
=
\|\partial_1W\|_2^2\delta_{ij}.
\]
Hence \(\ell=0\).
\vskip 0.1in

We are left with
\[
Lh=-\nu W.
\]
Consider the family of positive radial solutions
\[
W_\lambda(x)
=
\lambda^{\frac{1}{p-2}}
W_1(\sqrt{\lambda}\,x),
\]
which satisfies
\[
-\Delta W_\lambda+\lambda W_\lambda=W_\lambda^{p-1}.
\]
Differentiating with respect to \(\lambda\) at \(\lambda=\lambda_0\), we obtain
\[
L(\partial_\lambda W_{\lambda_0})=-W.
\]
Therefore,
\[
h=\nu\,\partial_\lambda W_{\lambda_0}+t,
\qquad
t\in\ker L.
\]
By (K2), \(t\) is a linear combination of the derivatives \(\partial_iW\), and hence
\[
\langle W,t\rangle=0.
\]
The second component of \(\mathcal M(h,\nu,\ell)=0\) gives
\[
0=\langle W,h\rangle
=
\frac{\nu}{2}
\frac{d}{d\lambda}\|W_\lambda\|_2^2
\Big|_{\lambda=\lambda_0}.
\]
Since
\[
\|W_\lambda\|_2^2
=
\lambda^{\frac{10-3p}{2(p-2)}}\|W_1\|_2^2,
\]
and \(p\neq \frac{10}{3}\), the derivative above is nonzero. Hence \(\nu=0\). Thus \(h=t\in\ker L\).
\vskip 0.1in

Finally, the last three components of \(\mathcal M(h,\nu,\ell)=0\) imply
\[
\langle h,\partial_iW\rangle=0,
\qquad i=1,2,3.
\]
Since \(h\in\operatorname{span}\{\partial_iW\}_{i=1}^3\), it follows that \(h=0\). Therefore,
\[
\ker\mathcal M=\{0\},
\]
and the result follows.
\end{proof}

\subsubsection*{Step 4. Local uniqueness modulo translations}

\begin{Lemma}\label{lem:unique}
There exist \(\delta_1>0\) and \(\varepsilon_0>0\) such that, for every
\[
0\leq\varepsilon<\varepsilon_0,
\]
the equation
\[
\mathcal G(w,\lambda,\beta,\varepsilon)=0
\]
has a unique solution
\[
(w_\varepsilon,\lambda_\varepsilon,\beta_\varepsilon)
\]
in the neighborhood
\[
\left\{
(w,\lambda,\beta):
\|w-W\|_{H^1}
+|\lambda-\lambda_0|
+|\beta|
<\delta_1
\right\}.
\]
In particular, if \((w,\lambda)\) solves \eqref{eq:EL} and satisfies
\[
\langle w-W,\partial_iW\rangle=0,
\qquad i=1,2,3,
\]
together with
\[
\|w-W\|_{H^1}<\frac{\delta_1}{2},
\qquad
|\lambda-\lambda_0|<\frac{\delta_1}{2},
\]
then $\beta_{\epsilon}=0$ and
\[
(w,\lambda)=(w_\varepsilon,\lambda_\varepsilon).
\]
\end{Lemma}

\begin{proof}
The first assertion follows from Lemma~\ref{lem:nondeg} and the implicit function theorem. For the second assertion, observe that \((w_\varepsilon,\lambda_\varepsilon,0)\) is a zero of \(\mathcal G(\cdot,\cdot,\cdot,\varepsilon)\) in the above neighborhood; uniqueness then gives the conclusion.
\end{proof}

To remove the translation degeneracy, we introduce a local slice.

\begin{Lemma}[Translation slice]\label{lem:slice}
There exist \(r_0>0\), a \(C^1\)-map
\[
z:B_{r_0}(W)\subset H^1(\mathbb R^3)\to\mathbb R^3,
\]
and a function \(\rho:[0,r_0)\to[0,\infty)\), with \(\rho(s)\to0\) as \(s\to0\), such that, for every \(w\in B_{r_0}(W)\),
\[
\left\langle
w(\cdot+z(w))-W,\partial_iW
\right\rangle=0,
\qquad i=1,2,3,
\]
and
\[
\|w-W\|_{H^1}\leq s
\quad\rightarrow\quad
\|w(\cdot+z(w))-W\|_{H^1}\leq \rho(s).
\]
\end{Lemma}

\begin{proof}
 Note that
\[
\langle W,\partial_j W\rangle
=\int_{\mathbb R^3}\partial_j\left(\frac{W^2}{2}\right)\,dx=0.
\]
Therefore, it suffices to show that there exists \(z\in\mathbb R^3\) such that
\[
\left\langle w(\cdot+z),\partial_i W\right\rangle=0,
\qquad i=1,2,3.
\]

Define
\[
\Psi(w,z)
:=
\left(
\int_{\mathbb R^3}w(x)\partial_iW(x-z)\,dx
\right)_{i=1}^3.
\]
Then \(\Psi\) is \(C^1\), \(\Psi(W,0)=0\), and
\[
D_z\Psi(W,0)
=
\|\partial_1W\|_2^2\,\mathrm{Id}_{\mathbb R^3},
\]
which is invertible. The implicit function theorem provides the map \(z(w)\). The estimate involving \(\rho\) follows from the continuity of
$w\mapsto w(\cdot+z(w))
$
in \(H^1(\mathbb R^3)\).
\end{proof}

\subsubsection*{Step 5. Proof of Theorem~\ref{thm2.1}}

By \eqref{eq:mult}, property (K1), the Gagliardo--Nirenberg inequality, and the Hardy--Littlewood--Sobolev inequality, there exists \(C>0\), independent of \(\varepsilon\in[0,1]\), such that
\begin{equation}\label{eq:mult-est}
|\lambda_w-\lambda_0|
\leq
C\|w-W\|_{H^1}+C\varepsilon,
\end{equation}
whenever \(w\in\mathcal D^\varepsilon\) and
\[
\|w-W\|_{H^1}\leq1.
\]

Choose
\[
r\in\left(0,\min\{r_0,1\}\right)
\]
such that
\[
\rho(r)<\frac{\delta_1}{2},
\qquad
Cr<\frac{\delta_1}{4}.
\]
By Lemma~\ref{lem:concentration}, after possibly decreasing \(\varepsilon_0\), we may assume that for every
\[
0<\varepsilon<\varepsilon_0
\]
and every \(v\in\mathcal K^\varepsilon\), there exists \(y\in\mathbb R^3\) such that
\[
\|v(\cdot+y)-W\|_{H^1}<\frac r2,
\qquad
|\lambda_v-\lambda_0|<\frac{\delta_1}{2}.
\]
We set
\[
\tau:=\frac r2.
\]

Let
\[
u\in\mathcal D^\varepsilon,
\qquad
v\in\mathcal K^\varepsilon,
\qquad
\|u-v\|_{H^1}<\tau.
\]
Since the equation, the energy, and all relevant constraints are translation invariant, we may translate both \(u\) and \(v\) by the same vector and assume that
\[
\|v-W\|_{H^1}<\frac r2<r.
\]
Then
\[
\|u-W\|_{H^1}
\leq
\|u-v\|_{H^1}
+\|v-W\|_{H^1}
<r.
\]

Using \eqref{eq:mult-est}, we obtain
\begin{equation}\label{E1}
|\lambda_u-\lambda_0|
\leq
Cr+C\varepsilon
<
\frac{\delta_1}{2},~|\lambda_v-\lambda_0|
\leq
Cr+C\varepsilon
<
\frac{\delta_1}{2},
\end{equation}
provided \(\varepsilon\) is sufficiently small.
\vskip 0.1in

By Lemma~\ref{lem:slice}, there exists a map \[
z:B_{r}(W)\subset H^1(\mathbb R^3)\to\mathbb R^3\]
 such that
\begin{equation}\label{E2}
\langle \widetilde u-W,\partial_iW\rangle
=
\langle \widetilde v-W,\partial_iW\rangle
=
0,
\qquad i=1,2,3,
\end{equation}
where
\[
\widetilde u:=u(\cdot+z(u)),
\qquad
\widetilde v:=v(\cdot+z(v)).
\]
and
\begin{equation}\label{E3}
    \|\widetilde u-W\|_{H^1},
\ \|\widetilde v-W\|_{H^1}
\leq
\rho(r)
<
\frac{\delta_1}{2}.
\end{equation}
Moreover,  \(\widetilde u\) and \(\widetilde v\) still solve \eqref{eq:EL}, with the same respective Lagrange multipliers \(\lambda_u\) and \(\lambda_v\), since translations preserve the equation. Now we have proved \eqref{E1}-\eqref{E3}, then  Lemma~\ref{lem:unique} now implies
\[
\widetilde u=\widetilde v=w_\varepsilon~\text{and}~\lambda_u=\lambda_v=\lambda_{\epsilon}.
\]
Therefore,
\[
u=v(\cdot+z(v)-z(u)).
\]
Since $v\in \mathcal K^\varepsilon $ and \(\mathcal K^\varepsilon\) is translation invariant, it follows that
\[
u\in\mathcal K^\varepsilon.
\]
This implies  \(\mathcal K^\varepsilon\) is isolated inside \(\mathcal D^\varepsilon\).

\vskip 0.1in

Finally, returning to the original variables through the scaling map \(T_a\), note that \(T_a\) and \(T_a^{-1}\) are bounded linear isomorphisms of \(H^1(\mathbb R^3)\), with operator norms depending on \(a\). Hence there exists \(C_a>0\) such that
\[
\operatorname{dist}_{H^1}(T_a w,\mathcal K_a)
\leq
C_a\,\operatorname{dist}_{H^1}(w,\mathcal K^\varepsilon).
\]
Thus, choosing
\[
\tau_a:=\frac{\tau}{C_a},~a_*=\epsilon_0 ^{\frac{3p-10}{8(p-3)}},
\]
which yields the conclusion of Theorem~\ref{thm2.1}.
\qed

\subsection{Proof of Theorem \ref{thm2}}
By Theorem \ref{thm2.1}, we know \(\mathcal K_a\) is isolated in the constrained critical set \(\mathcal D_a\), in the sense that there exists \(\tau_a>0\) such that
\begin{equation}
\label{app.isolation-assumption}
u\in\mathcal D_a,\qquad
\operatorname{dist}_{H^1}(u,\mathcal K_a)<\tau_a
\quad\rightarrow\quad
u\in\mathcal K_a,
\end{equation}
where
\[
\operatorname{dist}_{H^1}(u,\mathcal K_a)
:=
\inf_{v\in\mathcal K_a}
\|u-v\|_{H^1(\mathbb R^3)}.
\]

\begin{proof}[Proof of Theorem \ref{thm2}]
We just need to prove $m_a$ is not an accumulation point from
above of the critical values of $J_\infty|_{S_a}$, since the case from below is similar. We argue by contradiction. Suppose that $m_a$ is an accumulation point from
above of the critical values of $J_\infty|_{S_a}$. Then there exists a
sequence $\{u_n\}\subset\mathcal D_a$ such that
\begin{equation}
\label{app:critical-sequence}
m_a<J_\infty(u_n),
\qquad
J_\infty(u_n)\rightarrow m_a ~(n\rightarrow\infty)
\end{equation}
and 
\begin{equation}
\label{app:criticality}
\nabla_{S_a}J_\infty(u_n)=0
\quad\text{for~ every ~}n.
\end{equation}
Clearly, $\{u_n\}\subset \mathcal{V}_a$. Therefore, $\{u_n\}$ is a constrained Palais--Smale sequence for
$J_\infty|_{S_a}$ at the level $m_a$. Then arguing as \cite{BJ2013}, there exists $a_0>0$ (decreasing $a_0$ if necessary) such that for any $a\in(0,a_0)$, there exists
$u\in H^1(\mathbb R^3)$ such that
\begin{equation}
\label{app:strong-convergence}
u_n\rightarrow u
\quad\text{strongly~ in ~}H^1(\mathbb R^3),
\end{equation}
so that
$
\|u\|_2
=
\lim\limits_{n\to\infty}\|u_n\|_2
=
a.
$
By the Hardy-Littlewood-Sobolev inequality and Lebesgue dominated convergence theorem, we know $B(u_n)\to B(u)$, together with
\eqref{app:strong-convergence} it yields
\[
\nabla_{S_a}J_\infty(u)=\lim_{n\to\infty}\nabla_{S_a}J_\infty(u_n)=0,\quad J_\infty(u)
=
\lim_{n\to\infty}J_\infty(u_n)
=
m_a.
\]
Therefore,
\[
u\in\mathcal K_a.
\]

Since $u\in\mathcal K_a$, we have
\[
\operatorname{dist}_{H^1}(u_n,\mathcal K_a)
\leq
\|u_n-u\|_{H^1(\mathbb R^3)}
\rightarrow0.
\]
Thus, for all sufficiently large $n$,
\[
\operatorname{dist}_{H^1}(u_n,\mathcal K_a)<\tau_a.
\]
Since $u_n\in\mathcal D_a$, the isolation property
 of $\mathcal{ K}_a$ implies that
\[
u_n\in\mathcal K_a
\quad\text{for ~all~ sufficiently~ large ~}n.
\]
By the definition of $\mathcal K_a$, this yields
\[
J_\infty(u_n)=m_a
\quad\text{for ~all~ sufficiently~ large ~}n.
\]
This contradicts the strict inequality
\[
J_\infty(u_n)>m_a
\quad\text{for ~every ~}n,
\]
which follows from \eqref{app:critical-sequence}.
\vskip 0.1in

Therefore, $m_a$ is not an accumulation point from above of the critical
values of $J_\infty|_{S_a}$ and Theorem \ref{thm2}
 is proved.
 \end{proof}
\color{black}
\section{Proof of Theorem \ref{thm1.1} }\label{sec3}
\setcounter{equation}{0}
\setcounter{Assumption}{0} \setcounter{Theorem}{0}
\setcounter{Proposition}{0} \setcounter{Corollary}{0}
\setcounter{Lemma}{0} \setcounter{Definition}{0}
\par
\subsection{Some essential lemmas}
For any $s\in \mathbb{R}$ and $u\in H^1(\mathbb{R}^3)$, we introduce the scaling
\begin{equation}
\label{def-scaling}
  s*u(x):=e^{\frac{3}{2}s}u(e^sx)=u^{e^s}
\end{equation}
which preserves the $L^2$-norm, that is $||s*u||_2=||u||_2$ for all $s\in \mathbb{R}$ and $u\in H^1(\mathbb{R}^3)$. For $R,\,s_2>0$ and $s_1<0$, we define
\begin{equation*}
  Q:=B_R(0)\times [s_1,s_2]\subset \mathbb{R}^3\times \mathbb{R}.
\end{equation*}
From now on, we always assume $a\in(0,a_0)$ ($a_0$ is given in Theorem 1.1), $u_a$ is a solution of (\ref{eq1.7}) and $J_{\infty}(u_a)=m_a$.
\vskip 0.1in

We define the set
\begin{equation*}
  \Gamma_a:=\{\gamma:Q\rightarrow S_a|~\gamma~\text{continuous},\gamma(y,s)=s*u_{a}(\cdot-y)~\text{for~all}~(y,s)\in \partial Q\}
\end{equation*}
and the min-max value by
\begin{equation*}
  c_{V,a}:=\inf_{\gamma\in \Gamma_a}\max_{(y,s)\in Q}J_{V}(\gamma(y,s)),
\end{equation*}
where $J_V$ is defined in (\ref{eq1.5}). In order to find a solution whose energy is given by $c_{V,a}$, a crucial step is to prove that
\begin{equation}\label{e2.1}
  \sup_{\gamma\in \Gamma_a}\max_{(y,s)\in \partial Q}J_{V}(\gamma(y,s))<c_{V,a}
\end{equation}
for some suitable $Q$, which yields that $J_V$ has a linking geometry. Moreover we recall the following Lemma, which is a special case of \cite[Theorem 4.5]{G1993} and will give existence of a Palais-Smale sequence of $J_V$.
\begin{Lemma}\label{lem2.1}
Let $M$ be a Hilbert manifold, $\mathcal{I}\in C^1(M,\mathbb{R})$ be a given functional and $K\subset M$ be compact. Suppose that the subset
 \begin{equation*}
   \mathcal{C}\subset \{C\subset M:C ~\text{is~compact},K\subset C\}
 \end{equation*}
 is homotopy--stable, i.e., it is invariant with respect to deformations leaving $K$ fixed. Moreover, let
 \begin{equation*}
   \max_{u\in K}\mathcal{I}(u)<c:=\inf_{C\subset  \mathcal{C}}\max_{u\in C} \mathcal{I}(u)\in \mathbb{R},
 \end{equation*}
let $\{\sigma_n\}\subset\mathbb{R} $ be a sequence such that $\sigma_n\rightarrow0$ and $\{C_n\}\subset \mathcal{C}$ be a sequence such that
\begin{equation*}
  0\leq \max_{u\in C_n}\mathcal{I}(u)-c\leq \sigma_n.
\end{equation*}
Then there exists a sequence $\{v_n\}\subset M$ satisfying
\begin{description}
  \item[(1)] $|\mathcal{I}(v_n)-c|\leq \sigma_n$,
  \item[(2)] $||\nabla_M\mathcal{I}(v_n)||\leq C_1\sqrt{\sigma_n}$,
  \item[(3)] dist$(v_n,C_n)\leq C_2\sqrt{\sigma_n}$.
\end{description}
 \end{Lemma}

For $\lambda>0$, set
\begin{equation*}
   J_{V,\lambda}(u):=\frac{1}{2}\int_{\mathbb{R}^3}|\nabla u|^2dx+\frac{1}{2}\int_{\mathbb{R}^3}V(x)u^2dx+\frac{\lambda}{2}\int_{\mathbb{R}^3}u^2dx+\frac{1}{4}B(u)
    -\frac{1}{p}\int_{\mathbb{R}^3}|u|^pdx
 \end{equation*}
and
\begin{equation*}
   J_{\infty,\lambda}(u):=\frac{1}{2}\int_{\mathbb{R}^3}|\nabla u|^2dx+\frac{\lambda}{2}\int_{\mathbb{R}^3}u^2dx+\frac{1}{4}B(u)
    -\frac{1}{p}\int_{\mathbb{R}^3}|u|^pdx.
 \end{equation*}
To study the behavior of the Palais-Smale sequences, we need the following splitting result.
 \begin{Lemma}[Splitting Lemma]\label{lem2.2}
 Let $\{v_n\}\subset H^1(\mathbb{R}^3)$ be a Palais-Smale sequence for $J_{V,\lambda}$ such that $v_n\rightharpoonup v$ in $H^1(\mathbb{R}^3)$. Then there exists an integer $k\geq0$, $k$ non-trivial solutions $w^1,\cdots,w^k\in H^1(\mathbb{R}^3)$ to the limit equation
 \begin{equation}\label{limit}
   -\Delta w+\lambda w+(|x|^{-1}*|u|^2)u=|w|^{p-2}w
 \end{equation}
 and $k$ sequences $\{y_n^j\}_n\subset \mathbb{R}^3,1\leq j\leq k$ such that $|y_n^j|\rightarrow\infty$ as $n\rightarrow\infty$ and
 \begin{equation}\label{eq2.1}
   v_n=v+\sum_{j=1}^kw^j(\cdot-y_n^j )+o(1)~\text{strongly~in}~H^1(\mathbb{R}^3).
 \end{equation}
 Furthermore, one has
 \begin{equation}\label{2.2}
   ||v_n||_2^2=||v||_2^2+\sum_{j=1}^k||w^j||_2^2+o(1)
 \end{equation}
 and
 \begin{equation}\label{2.3}
   J_{V,\lambda}(v_n)\rightarrow J_{V,\lambda}(v)+\sum_{j=1}^kJ_{\infty,\lambda}(w^j)~\text{as}~n\rightarrow\infty.
 \end{equation}
 \end{Lemma}
For the proof of Lemma \ref{lem2.2} we can refer to \cite[Lemma 3.1]{28}, the only difference being the presence of the non-local term. This can be overcome by using the splitting properties of the non-local term, see \cite[Lemma 2.2]{zz}. In fact, we can prove that if $v_n\rightharpoonup v$ in $H^1(\mathbb{R}^3)$, then
\begin{equation*}
 \int_{\mathbb{R}^3} \phi_{v_n}|v_n|^2dx-\int_{\mathbb{R}^3} \phi_{v}|v|^2dx=\int_{\mathbb{R}^3} \phi_{v_n-v}|v_n-v|^2dx+o(1),
\end{equation*}
where $\phi_u:=(|x|^{-1}*|u|^2)$. It is noteworthy that $\lambda>0$ is essential here.

\subsection{The linking geometry}
In the sequel, we will prove that $J_{V}$ fulfils the linking geometry, which will be used to prove (\ref{e2.1}). To this aim, we now recall the notion of barycenter of the function $u\in H^1(\mathbb{R}^3)\setminus\{0\}$ introduced in \cite{BW,CP}.
\vskip 0.1in

Set
\begin{equation}\label{eq2.2}
  \nu(u)(x):=\frac{1}{|B_1(0)|}\int_{B_1(x)}|u(y)|dy.
\end{equation}
Noting that $\nu(u)$ is bounded and continuous, one can define
\begin{equation*}
  \hat{u}(x):=\big[\nu(u)(x)-\frac{1}{2}\max \nu(u)(x)\big]^+,
\end{equation*}
which is continuous and has compact support, and
\begin{equation*}
  \beta(u):=\frac{1}{||\hat{u}||_1}\int_{\mathbb{R}^3}\hat{u}(x)xdx.
\end{equation*}
Since $\hat{u}$ has compact support, it is easy to check $\beta$ is well defined in $H^1(\mathbb{R}^3)\setminus\{0\}$.
Moreover, $\beta$ satisfies the following properties:
\vskip 0.1in
\begin{itemize}
  \item $\beta$ is continuous in $H^1(\mathbb{R}^3)\setminus\{0\};$
  \item if $u$ is radial, then $\beta(u)=0$;
  \item $\beta(tu)=\beta(u)$ for all $t\neq0$ and $u\in H^1(\mathbb{R}^3)\setminus\{0\};$
  \item $\beta(u_y)=\beta(u)+y$, where $u_y=u(x-y)$ for $y\in \mathbb{R}^3$ and $u\in H^1(\mathbb{R}^3)\setminus\{0\}.$
\end{itemize}
\vskip 0.1in
We define the following sets
\begin{equation*}
  \mathcal{D}:=\{D\subset S_a:~D~\text{is~compact,~connected},s_1*u_a,s_2*u_a\in D\},
\end{equation*}
\begin{equation*}
  \mathcal{D}_0:=\{D\in \mathcal{D}:\beta(u)=0,\,\forall\, u\in D\},
\end{equation*}
\begin{equation*}
  \mathcal{D}_r:=\{D\in \mathcal{D}_0:\, u\in H_{rad}^1(\mathbb{R}^3),\,\forall\, u\in D\}.
\end{equation*}
Obviously, $\mathcal{D}_r\subset \mathcal{D}_0\subset \mathcal{D}.$
We define the associated min-max values for the functional $J_{\infty}$ of above sets by
\begin{equation*}
  c_a:=\inf_{D\subset \mathcal{D}}\max_{u\in D}J_{\infty}(u),
\end{equation*}
\begin{equation*}
  c_a^0:=\inf_{D\subset \mathcal{D}_0}\max_{u\in D}J_{\infty}(u),
\end{equation*}
\begin{equation*}
  c_a^r:=\inf_{D\subset \mathcal{D}_r}\max_{u\in D}J_{\infty}(u).
\end{equation*}
From \cite{BJ2013}, we can deduce that $\tilde{m}_a:=\inf\limits_{g\in  \mathcal{\tilde{G}}_a}\max\limits_{t\in[0,1]}J_{\infty}(g(t))=m_a$, where
\begin{equation*}
 \mathcal{\tilde{G}}_a=\{g\in C([0,1], S_a):g(0)=s_1*u_a,g(1)=s_2*u_a\},
\end{equation*}
provided $s_1<0<s_2$ and $|s_1|,\,s_2$ are large enough. In fact, it is easy to see that $ \mathcal{\tilde{G}}_a\subset  \mathcal{G}_a$, so $m_a\leq \tilde{m}_a$. On the other hand, setting
\begin{center}
$\tilde{g}(t)=\big((1-t)s_1+ts_2\big)*u_a$,
\end{center}
we have $\tilde{g}(t)\in \mathcal{\tilde{G}}_a$, so that
\begin{equation*}
  \tilde{m}_a\leq \max_{t\in[0,1]}J_{\infty}(\tilde{g}(t))=J_{\infty}(u_a)=m_a,
\end{equation*}
which implies $\tilde{m}_a\leq m_a$.
\begin{Lemma}\label{lem2.3}
$c_a=c_a^0=c_a^r=m_a$.
\end{Lemma}
\begin{proof}
We can easily check $c_a^r\geq c_a^0\geq c_a.$ To prove this lemma, it is sufficient to prove
 \begin{center}
 $c_a\geq m_a$ and $m_a\geq c_a^r$.
\end{center}
By (\ref{eq1.7}), we know that $$\max\limits_{s\in[s_1,s_2]}J_{\infty}(s*u_a)=m_a,$$
so that $ m_a\geq c_a^r$.
\vskip 0.1in

Finally we assume by contradiction that $m_a>c_a$. By definition of $c_a$, there exists $\tilde{D}\subset \mathcal{D}$ such that $\max\limits_{u\in \tilde{D}}J_{\infty}(u)<m_a$, thus for some $\delta$-neighborhood of $\tilde{D}$ ($\delta>0$), denoted by $U_{\delta}(\tilde{D})$, we have $\sup\limits_{u\in U_{\delta}(\tilde{D})}J_{\infty}(u)<m_a$. Note that $U_{\delta}(\tilde{D})$ is open and connected, so in particular it is path-connected. Then there is a path $g\in \mathcal{G}_a$ such that
\begin{equation*}
  \max_{t\in[0,1]}J_{\infty}(g(t))<m_a,
\end{equation*}
which contradicts to the definition of $m_a$.
\end{proof}
Set
\begin{equation*}
  L_a:=\inf\limits_{D\in \mathcal{D}_0}\max\limits_{u\in D}J_{V}(u).
\end{equation*}
\begin{Lemma}\label{lem2.4} The following results hold:\\
(i) $L_a>m_a.$\\
(ii) For any $a>0$, there holds $c_{V,a}\geq L_a$.
\end{Lemma}
\begin{proof}
$(i)$ Since $V(x)\geq0$, together with Lemma \ref{lem2.3}, we get for all $D\in \mathcal{D}_0$,
\begin{equation}\label{eq2.1}
  \max_{u\in D}J_V(u)\geq \max_{u\in D}J_{\infty}(u)\geq c_a^0=m_a.
\end{equation}
Assume that there exists a sequence $D_n\in \mathcal{D}_0$ such that
\begin{equation}\label{eq2.3}
  \max_{u\in D_n}J_V(u)\rightarrow m_a.
\end{equation}
Then (\ref{eq2.1}) yields that
\begin{equation*}
  \max_{u\in D_n}J_{\infty}(u)\rightarrow m_a.
\end{equation*}
Arguing as in \cite[Lemma 2.4]{JJ1997}, we define an auxiliary functional
$\tilde{J}_{\infty}:H^1(\mathbb{R}^3)\times \mathbb{R}\rightarrow \mathbb{R}$ by
\begin{equation*}
 \tilde{J}_{\infty}(u,s):=J_{\infty}(s*u)
\end{equation*}
constrained to $M:=S_a\times \mathbb{R}$. Then we apply Lemma \ref{lem2.1} with
\begin{equation*}
  K:=\{(s_1*u_a,0),(s_2*u_a,0)\}
\end{equation*}
and
\begin{equation*}
  \mathcal{C}:=\{C\subset M:C~\text{is~compact,~connected},K\subset C\}.
\end{equation*}
We claim that
\begin{equation*}
  \tilde{c}_a:=\inf_{C\in  \mathcal{C}}\max_{(u,s)\in C}\tilde{J}_{\infty}(u,s)=c_a=m_a.
\end{equation*}
In fact, $\mathcal{D}\times\{0\}\subset \mathcal{C}$, thus $c_a\geq \tilde{c}_a$. For any $C\in \mathcal{C}$, setting $D:=\{s*u:(u,s)\in C\}\in \mathcal{D}$, we have
\begin{equation*}
  \max_{(u,s)\in C}\tilde{J}_{\infty}(u,s)=\max_{(u,s)\in C}J_{\infty}(s*u)=\max_{v\in D}J_{\infty}(v),
\end{equation*}
which yields $c_a\leq  \tilde{c}_a$. Hence our claim holds.
\vskip 0.1in

Using Lemma \ref{lem2.1}, there exists a sequence $(u_n,s_n)\in S_a\times \mathbb{R}$ such that
\begin{description}
  \item[(1)] $|\tilde{J}_{\infty}(u_n,s_n)-m_a|\rightarrow0$ as $n\rightarrow\infty$,
  \item[(2)] $||\nabla _{S_a\times \mathbb{R}}\tilde{J}_{\infty}(u_n,s_n)||\rightarrow0$ as $n\rightarrow\infty$,
    \item[(3)] dist$((u_n,s_n),D_n\times \{0\})\rightarrow0$ as $n\rightarrow\infty$.
\end{description}
Moreover, we can see that $v_n:=s_n*u_n\in S_a\subset H^1(\mathbb{R}^3) $ is a Palais-Smale sequence for $J_{\infty}$ on $S_a$ at the level $m_a$. Equivalently, there exists a sequence of Lagrange multipliers $\lambda_n\in \mathbb{R}$ such that
\begin{equation}\label{eq2.4}
  J_{\infty}(v_n)=\frac{1}{2}||\nabla v_n||_2^2+\frac{1}{4}B(v_n)-\frac{1}{p}||v_n||_p^p\rightarrow m_a,
\end{equation}
\begin{equation}\label{eq2.5}
  ||J'_{\infty}(v_n)-\lambda_n v_n||_{(H^1(\mathbb{R}^3))'}\rightarrow 0
\end{equation}
\begin{equation}\label{eq2.6}
  ||\nabla v_n||_2^2+\frac{1}{4}B(v_n)-\frac{3(p-2)}{2p}||v_n||_p^p\rightarrow 0.
\end{equation}
as $n\rightarrow\infty$. Using that $F(v_n)\rightarrow 0$ and (\ref{eq2.4}) (see (\ref{eq1.9}) for the definition of $F$), we have
\begin{equation}\label{eq2.7}
 m_a+o(1)=J_{\infty}(v_n)-\frac{2}{3(p-2)}F(v_n)=\frac{3p-10}{6(p-2)}||\nabla v_n||_2^2+\frac{3p-8}{12(p-2)}B(v_n).
\end{equation}
Since $p\in(\frac{10}{3},6)$ and $B(u)\geq0$ for any $u\in H^1(\mathbb{R}^3)$, (\ref{eq2.7}) gives that $\{v_n\}\subset S_a$ is  a bounded Palais-Smale sequence for $J_{\infty}$ restricted to $S_a$, therefore, by \cite[Proposition 4.1]{BJ2013}, there exist $v_a\in H^1(\mathbb{R}^3)$ and $\lambda_a\in \mathbb{R}$ satisfying as $n\rightarrow\infty,$
\begin{description}
  \item[(i)] $\lambda_n\rightarrow\lambda_a$,
  \item[(ii)] $v_n\rightharpoonup v_a$ in $ H^1(\mathbb{R}^3)$,
  \item[(iii)] $-\Delta v_a+\lambda_a v_a+(|x|^{-1}\ast|v_a|^2)v_a-|v_a|^{p-2}v_a=0,~\text{in}~H^{-1}(\mathbb{R}^{3}).$
\end{description}
Then arguing as in \cite[Lemma 4.2]{BJ2013}, there exists $\hat{a}\in(0,a_0)$ small enough such that for all $a\in(0,\hat{a})$, $\lambda_a>0$.
\vskip 0.1in

In the sequel, we will prove that $v_n\rightarrow v_a$ in $H^1(\mathbb{R}^3)$.
It follows from (\ref{eq2.5}) that for any $\psi\in H^1(\mathbb{R}^3)$,
\begin{equation}\label{eq2.8}
   \int_{\mathbb{R}^3}\nabla v_n\nabla \psi dx+\int_{\mathbb{R}^3}(|x|^{-1}*v_n^2)v_n\psi dx+\lambda_n\int_{\mathbb{R}^3}v_n\psi dx-\int_{\mathbb{R}^3}|v_n|^{p-2}v_n\psi dx=o(1).
\end{equation}
Therefore, $\{v_n\}$ is also a Palais-Smale sequence for $J_{\infty,\lambda}$ at level $m_a+\frac{\lambda}{2}a^2$. As a consequence, the splitting Lemma \ref{lem2.2} implies that
\begin{equation*}
   v_n=v_a+\sum_{j=1}^kw^j(\cdot-y_n^j )+o(1)~\text{strongly~in}~H^1(\mathbb{R}^3),
\end{equation*}
where $k\geq0$ and $w^j\neq0$ ($1\leq j\leq k$) are solutions to
\begin{equation*}
   -\Delta w+\lambda w+(|x|^{-1}*|w|^2)w=|w|^{p-2}w
 \end{equation*}
 and $|y_n^j|\rightarrow\infty$. Moreover,
 \begin{equation}\label{2.2}
   ||v_n||_2^2=||v_a||_2^2+\sum_{j=1}^k||w^j||_2^2+o(1).
 \end{equation}
 Setting $\gamma:=||v_a||_2,\rho_j:=||w^j||_2$, we can see that $a^2=\gamma^2+\sum\limits_{j=1}^k\rho_j^2$. In addition, we have
 \begin{equation}\label{2.3}
   J_{\infty}(v_n)+\frac{\lambda}{2}a^2= J_{\infty}(v_a)+\frac{\lambda}{2}\gamma^2+\sum_{j=1}^k\big(J_{\infty }(w^j)+\frac{\lambda}{2}\rho_j^2\big)+o(1)
 \end{equation}
and hence
 \begin{equation*}
   J_{\infty}(v_n)= J_{\infty}(v_a)+\sum_{j=1}^kJ_{\infty }(w^j)+o(1).
 \end{equation*}
 If $v_a$ and $w^j$ are nontrivial, from \cite{BJ2013}, one can get
 \begin{equation*}
   J_{\infty}(v_a)\geq m_{\gamma}\geq m_a~\text{and}~J_{\infty}(w^j)\geq m_{\rho_j}\geq m_a.
 \end{equation*}
 Then
 \begin{equation*}
   m_a+o(1)=J_{\infty}(v_n)=J_{\infty}(v_a)+\sum_{j=1}^kJ_{\infty }(w^j)+o(1)\geq m_a,
 \end{equation*}
hence we can deduce that $k=1$ and $v_a=0$ or $k=0$ and $v_a\neq0$. In the sequel, we will show $v_a\neq0$. Assuming by contradiction that $k=1$ and $v_a=0$, then $ v_n=w^1(\cdot-y_n^1 )+o(1)$, that is $v_n(\cdot+y_n^1)=w^1(x )+o(1)$. Since $\text{dist}((u_n,s_n),D_n\times\{0\})\rightarrow0$ as $n\rightarrow\infty$, we get $v_n=\psi_n+o(1)$ with $\psi_n\in D_n$. Using the continuity of $\beta$, we obtain $\beta(\psi_n)=0$. In addition, $\beta(w^1)=\beta(v_n(\cdot+y_n^1))+o(1)=\beta(\psi_n(\cdot+y_n^1))+o(1)=y_n^1+o(1),$ which contradicts the fact that $|y_n^1|\rightarrow \infty$ as $n\rightarrow\infty$. As a consequence we deduce that $k=0$ and $v_a\neq 0$, namely, $v_n\rightarrow v_a$ in $H^1(\mathbb{R}^3)$. 
Finally, as $n\rightarrow\infty$,
 \begin{equation*}
   J_{V}(v_n)=J_{\infty}(v_n)+\frac{1}{2}\int_{\mathbb{R}^3}V(x)v_n^2dx\rightarrow m_a+\frac{1}{2}\int_{\mathbb{R}^3}V(x)v_a^2dx>m_a,
 \end{equation*}
which contradicts (\ref{eq2.3}). Hence $(i)$ is proved.
\vskip 0.1in

 $(ii)$ Although the proof is similar to \cite[Proposition 3.5]{bm}, for the readers' convenience, we give the details. Recall that $Q=B_R(0)\times [s_1,s_2]$. For a given function $\gamma:Q\rightarrow S_a$ and $s\in[s_1,s_2]$, we define the map
 \begin{equation*}
   \chi_s: B_R(0)\rightarrow\mathbb{R}^3,~y\rightarrow \beta\circ\gamma(y,s).
 \end{equation*}
 Note that $ \chi_{s_i}(y)=0\Leftrightarrow y=0$ for $i=1,2$, and for any $y\in \partial B_R(0)$, $\chi_{s_i}(y)=y\neq0$. Thus we have $\text{deg}(\chi_{h},B_R(0),0)=1$ for all $s\in[s_1,s_2]$. By the degree theory, there exists a connected compact set $Q_0\subset Q$ such that $(0,s_i)\in Q_0$ for $i=1,2$ and $\beta\circ \gamma(y,s)=0$ for any $(s,y)\in Q_0$. Set $D_0:=\gamma(Q_0)$. Then we have
 \begin{equation*}
   \max_{(y,s)\in Q}J_V(\gamma(y,s))\geq \max_{u\in D_0}J_V(u),
 \end{equation*}
 which concludes the proof.
 \end{proof}
 \begin{Lemma}\label{lem2.5}
 For any $a>0$ and $\varepsilon>0$, there exist $\tilde{R}>0$ and $\tilde{s_1}<0<\tilde{s_2}$ such that for $Q=B_R(0)\times [s_1,s_2]$ with $R\geq \tilde{R}$, $s_1\leq \tilde{s_1}$, $s_2\geq \tilde{s_2}$, there holds
 \begin{equation*}
   \max_{(y,s)\in \partial Q}J_V(s\ast u_a(\cdot-y))<m_a+\varepsilon.
 \end{equation*}
   \end{Lemma}
 \begin{proof}
 Note that
 \begin{equation*}
   J_V(s\ast u_a(\cdot-y))=J_{\infty}(s\ast u_a(\cdot-y))+\frac{e^{3s}}{2}\int_{\mathbb{R}^3}V(x)|u_a(e^s(x-y))|^2dx
 \end{equation*}
 and
 \begin{equation*}
 \begin{aligned}
   J_{\infty}(s\ast u_a(\cdot-y))&=\frac{e^{2s}}{2}\int_{\mathbb{R}^3}|\nabla u_a|^2dx+\frac{e^{s}}{4}B(u_a)-\frac{e^{\frac{3}{2}(p-2)s}}{p}\int_{\mathbb{R}^3}|u_a|^pdx\\&=
   \begin{cases}
   O(e^{\frac{3}{2}(p-2)s})\rightarrow-\infty,~&\text{as}~s\rightarrow+\infty,\\
   O(e^{s})\rightarrow0,~&\text{as}~s\rightarrow-\infty.
   \end{cases}
   \end{aligned}
 \end{equation*}
 The remaining part is similar to \cite[Proposition 3.6]{bm}, we omit the details.

 \end{proof}

 It follows from Lemma \ref{lem2.4} and \ref{lem2.5} that one can choose $R>0$ and $s_1<0<s_2$ in such a way that
 \begin{equation*}
 \max_{(y,s)\in \partial Q}J_V(s\ast u_a(\cdot-y))<c_{V,a},
 \end{equation*}
which yields that $J_V$ has a linking geometry and hence there exists a Palais-Smale sequence of $J_V$ at level $c_{V,a}$.
\begin{Lemma}
\label{lemma-bound-mpV-level}
If $|s_1|$ and $s_2$ are large enough, then
\begin{equation}\label{eq2.9}
  c_{V,a}<(1+\theta)m_a.
\end{equation}
\end{Lemma}
\begin{proof}
The conclusion follows from the fact that
\begin{equation*}
   \begin{aligned}
  c_{V,a}&\leq \max_{(y,s)\in Q}\big \{J_{\infty}(s*u_a(\cdot-y))+\frac{1}{2}\int_{\mathbb{R}^3}V(x)(s*u_a)^2(x-y)dx\big\}\\&
  \leq m_a+\frac{1}{2}||V||_{\infty}a^2
     \end{aligned}
\end{equation*}
provided $|s_1|,s_2$ are large enough.
\end{proof}

\subsection{Construction of a bounded Palais-Smale sequence}
The above analysis proves the existence of a Palais-Smale sequence. In this subsequence, we will show that it is actually possible to construct a bounded Palais-Smale sequence. The strategy comes from \cite{JJ1997}.
\vskip 0.1in

For all $(u,s)\in H^1(\mathbb{R}^3)\times \mathbb{R}$, define the $C^1$ functional
\begin{equation}\label{eq2.10}
  \tilde{J}_V(u,s):=J_V(s*u)
\end{equation}
and the min-max value
\begin{equation*}
  \tilde{c}_{V,a}:=\inf_{\tilde{\gamma}\in \tilde{\Gamma_a}}\max_{(y,s)\in Q}\tilde{J}_V(\tilde{\gamma}(y,s)),
\end{equation*}
where
\begin{equation*}
  \tilde{\Gamma}_a:=\{\tilde{\gamma}\in C(Q,S_a\times \mathbb{R}):\tilde{\gamma}(y,s):=(s*u_a(\cdot-y),0)~\text{for~all}~(y,s)\in \partial Q\}.
\end{equation*}
Observe that $\tilde{c}_{V,a}=c_{V,a}$. Indeed, $\Gamma_a\times \{0\}\subset \tilde{\Gamma}_a$, so $c_{V,a}\geq \tilde{c}_{V,a}$. On the other hand, for any $\tilde{\gamma}=(u,s)\in \tilde{\Gamma}_a$, the curve $\gamma:=s*u\in \Gamma_a$ satisfies
\begin{equation*}
  \max_{(y,s)\in Q}\tilde{J}_V(\tilde{\gamma}(y,s))= \max_{(y,s)\in Q}J_V(\gamma(y,s)),
\end{equation*}
so $c_{V,a}\leq \tilde{c}_{V,a}$. Moreover, adapting the approach of \cite{JJ1997}, we can prove that if $(u_n,s_n)$ is a Palais- Smale sequence for $\tilde{J}_V$ and $s_n\rightarrow 0$, then $(s_n*u_n)$ is a Palais-Smale sequence for $J_V$. \\

Let $\tilde{g}_n\in \tilde{\Gamma}_a$ be a sequence such that
\begin{equation*}
  \max_{(y,s)\in Q}\tilde{J}_V(\tilde{g}_n(y,s))\leq c_{V,a}+\frac{1}{n}.
\end{equation*}
Applying Lemma \ref{lem2.1} to $\tilde{J}_V$ with
\begin{equation*}
  M:=S_a\times \mathbb{R},~K:=\{(s*u_a(\cdot-y),0):(y,s)\in \partial Q\},
\end{equation*}
\begin{equation*}
  \mathcal{C}:=\tilde{\Gamma}_a,~C_n:=\{\tilde{g}_n(y,s):(y,s)\in Q\},
\end{equation*}
one can conclude that there exist a sequence $(u_n,s_n)\in S_a\times \mathbb{R}$ and $\tilde{C}>0$ such that
\begin{equation}\label{eq2.11}
  c_{V,a}-\frac{1}{n}\leq \tilde{J}_V(u_n,s_n)\leq c_{V,a}+\frac{1}{n},
\end{equation}
\begin{equation}\label{eq2.12}
  \min_{(y,s)\in Q}||(u_n,s_n)-\tilde{g}_n(y,s)||_{H^1(\mathbb{R}^3)\times \mathbb{R}}\leq \frac{\tilde{C}}{\sqrt{n}},
\end{equation}
\begin{equation}\label{eq2.13}
  ||\nabla _{S_a\times \mathbb{R}}\tilde{J}_V(u_n,s_n)||\leq \frac{\tilde{C}}{\sqrt{n}}.
\end{equation}

Now we are ready to obtain a bounded Palais-Smale sequence.

\begin{Lemma}\label{lem2.7}
There exists a bounded Palais-Smale sequence $\{v_n\}\subset S_a$ such that $~\text{as}~n\rightarrow\infty,$
\begin{equation}\label{eq2.14}
  J_V(v_n)\rightarrow c_{V,a},~\nabla _{S_a}J_V(v_n)\rightarrow0
\end{equation}
and
\begin{equation}\label{e2.16}
  ||\nabla v_n||_2^2+\frac{1}{4}B(v_n)-\frac{3(p-2)}{2p}||v_n||_p^p+\frac{1}{2}\int_{\mathbb{R}^3}V(x)(3|v_n|^2+2v_n\nabla v_n\cdot x)dx\rightarrow0.
\end{equation}
such that the corresponding Lagrange multipliers
\begin{equation}\label{e2.17}
  \lambda_n:=-\frac{DJ_V(v_n)[v_n]}{a^2}
\end{equation}
converge to some $\lambda\in (\frac{6-p}{3p-10} \frac{m_a}{a^2},\frac{2(6-p)+\eta+8\theta}{3p-10}\frac{m_a}{a^2})$ provided $a>0$ is small enough.
\end{Lemma}
\begin{proof}
Choose a sequence $g_n\in \Gamma$ such that
\begin{equation*}
  \max_{(y,s)\in Q}J_V(g_n(y,s))\leq c_{V,a}+\frac{1}{n}.
\end{equation*}
Without loss of generality, we can assume that $g_n(y,s)\geq0$ a.e. in $\mathbb{R}^3$ due to the fact that $J_V(u)=J_V(|u|)$ for any $u\in H^1(\mathbb{R}^3)$. By (\ref{eq2.11})-(\ref{eq2.13}) with $\tilde{g}_n:=(g_n(y,s),0)\in \tilde{\Gamma}_a$, there exists $(u_n,s_n)\in H^1(\mathbb{R}^3)\times \mathbb{R}$ such that
\begin{equation*}
  J_V(s_n*u_n)\rightarrow c_{V,a}.
\end{equation*}
Moreover, we get
\begin{equation*}
  \min_{(y,s)\in Q}||(u_n,s_n)-\tilde{g}_n(y,s)||_{H^1(\mathbb{R}^3)\times \mathbb{R}}\leq \frac{\tilde{C}}{\sqrt{n}},
\end{equation*}
thus $s_n\rightarrow 0$ and there exists $(y_n,\bar{s}_n)\in B_R(0)\times [s_1,s_2]$ with $u_n-g_n(y_n,\bar{s}_n)\rightarrow0$ as $n\rightarrow\infty$.
\vskip 0.1in

Define $v_n:=s_n*u_n.$ Since $g_n(y_n,\tilde{s}_n)\geq0$ a.e. in $\mathbb{R}^3$, then $||u_n^-||_2\leq ||u_n-g_n(y_n,\tilde{s}_n)||_2=o(1)$, so that $u_n^-\rightarrow0$ a.e. in $\mathbb{R}^3$, up to a subsequence. So
\begin{equation}\label{eq2.15}
  ||v_n^-||_2\rightarrow0~\text{as}~n\rightarrow\infty,
\end{equation}
From the above analysis, we know that $\{v_n\}$ is a Palais-Smale sequence for $J_V$. Set $\tilde{w}_n:=(-s_n)*w$, then one can deduce that
\begin{equation*}
  \nabla (J_V-J_{\infty})(v_n)[w]=\int_{\mathbb{R}^3}V(e^{-s_nx})u_n\tilde{w}_ndx,
\end{equation*}
which means
\begin{equation*}
  DJ_V(v_n)[w]=D\tilde{J}_V(u_n,s_n)[(\tilde{w}_n,0)]+o(1)||\tilde{w_n}||.
\end{equation*}
Moreover, it is easy to see that $\int_{\mathbb{R}^3}v_nwdx=0$ is equivalent to $\int_{\mathbb{R}^3}u_n\tilde{w}dx=0$.
By the definition of $\tilde{w}_n$, we know that for $n$ large, $||\tilde{w}_n||^2_{H^1(\mathbb{R}^3)}\leq 2||w||^2_{H^1(\mathbb{R}^3)}$, thus (\ref{eq2.14}) holds.
\vskip 0.1in

Note that
\begin{equation*}
  D\tilde{J}_V(u_n,s_n)[(0,1)]\rightarrow0,~s_n\rightarrow0,~\text{as}~n\rightarrow\infty.
\end{equation*}
An explicit computation shows that
\begin{equation*}
  \partial_s\big(\int_{\mathbb{R}^3}V(x)e^{3s}u^2(e^sx)dx\big)=\int_{\mathbb{R}^3}V(x)(3e^{3s}u^2(e^sx)+2e^{3s}u(e^sx)\nabla u(e^sx)\cdot e^sx)dx
\end{equation*}
and
\begin{equation*}
  \partial_s J_{\infty}(s*u)=||\nabla v||_2^2+\frac{1}{4}B(v)-\frac{3(p-2)}{2p}||v||_p^p,
\end{equation*}
then we have $\text{as}~n\rightarrow\infty$,
\begin{equation*}
  ||\nabla v_n||_2^2+\frac{1}{4}B(v_n)-\frac{3(p-2)}{2p}||v_n||_p^p+\frac{1}{2}\int_{\mathbb{R}^3}V(x)(3|v_n|^2+2v_n\nabla v_n\cdot x)dx\rightarrow0,
\end{equation*}
which means $v_n$ almost satisfies the Pohozaev identity.
\vskip 0.1in

Set
\begin{equation}\label{eq2.16}
\begin{aligned}
  &A_n:=||\nabla v_n||_2^2, ~B_n:=\int_{\mathbb{R}^3}\int_{\mathbb{R}^3}\frac{|v_n(x)|^2|v_n(y)|^2}{|x-y|}dxdy,~C_n:=\int_{\mathbb{R}^3}V(x)v_n^2dx,\\
  &D_n:=\int_{\mathbb{R}^3}V(x)v_n\nabla v_n\cdot xdx,~E_n:=\int_{\mathbb{R}^3}|v_n|^pdx.
  \end{aligned}
\end{equation}
Hence we can rewrite (\ref{eq2.14})-(\ref{e2.17}) in the following form
\begin{equation}\label{eq2.17}
  A_n+C_n+\frac{1}{2}B_n-\frac{2}{p}E_n=2c_{V,a}+o(1),~\text{as}~n\rightarrow\infty,
\end{equation}
\begin{equation}\label{eq2.18}
  A_n+\frac{1}{4}B_n-\frac{3(p-2)}{2p}E_n+\frac{3}{2}C_n+D_n=o(1),~\text{as}~n\rightarrow\infty,
\end{equation}
\begin{equation}\label{eq2.19}
  A_n+C_n+\lambda_na^2+B_n=E_n+o(1)(a_n^{1/2}+1),~\text{as}~n\rightarrow\infty,
\end{equation}
therefore we infer that
\begin{equation*}
  \frac{3(p-2)-4}{2p}E_n=2c_{V,a}+\frac{1}{2}C_n+D_n-\frac{1}{4}B_n+o(1).
\end{equation*}
 As a consequence,
 \begin{equation}\label{eq2.20}
 \begin{aligned}
    A_n&=\frac{4}{3(p-2)-4}\big(2c_{V,a}+\frac{1}{2}C_n+D_n-\frac{1}{4}B_n\big)-C_n+2c_{V,a}-\frac{1}{2}B_n+o(1)\\&
    =\frac{3(p-2)}{3(p-2)-4}2c_{V,a}+\frac{3(4-p)}{3(p-2)-4}C_n+\frac{4}{3(p-2)-4}D_n-\frac{3p-8}{2(3(p-2)-4)}B_n.
    \end{aligned}
 \end{equation}
 Then using
 \begin{equation*}
   C_n:=\int_{\mathbb{R}^3}V(x)v_n^2dx\leq ||V||_{\infty}a^2<2\theta m_a,~c_{V,a}<(1+\theta)m_a,
 \end{equation*}
together with the fact $p\in(\frac{10}{3},6)$, we have
 \begin{equation*}
 \begin{aligned}
    0&\leq 2(3(p-2)-4)A_n=12(p-2)c_{V,a}+6(4-p)C_n+8D_n-(3p-8)B_n+o(1)\\&
    \leq 12(p-2)(m_a+\frac{1}{2}\|V\|_\infty a^2)+8||W||_{\infty}aA_n^{\frac{1}{2}}+o(1)\\&
    \leq 12(p-2)(1+\theta)m_a+8||W||_{\infty}aA_n^{\frac{1}{2}}+o(1),
    \end{aligned}
 \end{equation*}
 or equivalently,
 \begin{equation*}
   (3(p-2)-4)A_n-4||W||_{\infty}aA_n^{\frac{1}{2}}-6(p-2)(1+\theta)m_a+o(1)\leq0.
 \end{equation*}
This means
\begin{equation}\label{e2.20}
  (3(p-2)-4)A_n^{1/2}\leq 2||W||_{\infty}a+\sqrt{4||W||^2_{\infty}a^2+24(p-2)(3p-10)(1+\theta)m_a}+o(1),
\end{equation}
thus $A_n$ is bounded. Hence we get that $C_n,D_n$ are bounded. Moreover, the H\"{o}lder inequality gives that $B_n,E_n,\lambda_n$ are all bounded. Up to a subsequence, we have
\begin{equation*}
  A_n\rightarrow A\geq 0,~B_n\rightarrow B\geq0,~ C_n\rightarrow C\geq0, ~D_n\rightarrow D\in \mathbb{R},~\lambda_n\rightarrow\lambda\in \mathbb{R}.
\end{equation*}
Passing to the limit in (\ref{eq2.17})-(\ref{eq2.19}), one yields
\begin{equation*}
  A+C+\frac{1}{2}B-\frac{2}{p}E=2c_{V,a},
\end{equation*}
\begin{equation*}
  A+\frac{1}{4}B-\frac{3(p-2)}{2p}E+\frac{3}{2}C+D=0,
\end{equation*}
\begin{equation*}
  A+C+\lambda a^2+B=E.
\end{equation*}
\vskip 0.1in

In the sequel, we will prove that if $a>0$ is small enough, then $\lambda>0$. Note that
\begin{equation}
\label{est-lambda}
 \begin{aligned}
   \lambda a^2&=\frac{p-2}{p}E-\frac{1}{2}B-2c_{V,a}\\&
   =\frac{2(p-2)}{3(p-2)-4}\big(2c_{V,a}+\frac{1}{2}C+D-\frac{1}{4}B\big)-\frac{1}{2}B-2c_{V,a}\\&
   =\frac{6-p}{3(p-2)-4}2c_{V,a}+\frac{p-2}{3(p-2)-4}C+\frac{2(p-2)}{3(p-2)-4}D+\frac{6-2p}{3(p-2)-4}B\\&
   >\frac{6-p}{3(p-2)-4}2m_a+\frac{p-2}{3(p-2)-4}C+\frac{2(p-2)}{3(p-2)-4}D+\frac{6-2p}{3(p-2)-4}B.
    \end{aligned}
 \end{equation}
As a consequence, one can conclude that $\lambda>\frac{6-p}{3(p-2)-4} \frac{m_a}{a^2}$ if
 \begin{equation*}
   (6-p)m_a> 2(p-2)|D|+|6-2p|B.
 \end{equation*}
Testing the equation satisfied by $\phi_{v_n}$ with $\phi_{v_n}$ itself and using the H\"{o}lder inequality and the Sobolev embeddings, we have
$$||\nabla\phi_{v_n}||_2^2=\int_{\mathbb{R}^3}\phi_{v_n}v_n^2 \le c||\phi_{v_n}||_6 ||v_n||^2_{\frac{12}{5}}\le c||\nabla \phi_{v_n}||_2||v_n||^2_{\frac{12}{5}}$$
so that
$$||\nabla\phi_{v_n}||_2\le c||v_n||^2_{\frac{12}{5}}.$$
In particular, by the Gagliardo-Nirenberg inequality, we have
\begin{equation*}
\begin{aligned}
B&\leq \limsup_{n\to\infty}\int_{\mathbb{R}^3}\phi_{v_n}v_n^2 \leq c\limsup_{n\to\infty}||v_n||_{\frac{12}{5}}^4\leq\\
&c\limsup_{n\to\infty} ||\nabla v_n||_2||v_n||_2^{3}\le c A^{\frac{1}{2}}a^{3}\le c m_a^{\frac{1}{2}} a^{3},
\end{aligned}
\end{equation*}
where we use the fact $A_n=||\nabla v_n||_2^2\rightarrow A\geq0$ and that $W$ fulfils the upper bound (\ref{boundW}), so that $A\le c m_a$, for some constant $c>0$. For any $0<\varrho<6-p$, there exists $a_0>0$ such that if $0<a<a_0$,
\begin{equation}
\label{est-B}
B< \frac{\varrho}{|6-2p|}m_a.
\end{equation}
For above $\varrho,\,a>0$, using (\ref{e2.20}), one has
\begin{equation}
\label{est-D}
 \begin{aligned}
  2(p-2)|D|&\leq 2(p-2)||W||_{\infty}aA^{1/2}\\&
  \leq 2(p-2)||W||_{\infty}a \frac{2||W||_{\infty}a+\sqrt{4||W||^2_{\infty}a^2+24m_a(p-2)(3p-10)(1+\theta)}}{3(p-2)-4}\\&
  \leq (\eta-\varrho) m_a\le ((6-p)-\varrho)m_a,
    \end{aligned}
 \end{equation}
provided
\begin{equation}
\label{boundW}
||W||_{\infty}\leq  (\eta-\varrho)\left(8(p-2)\frac{\eta-\varrho+12(p-2)^2(1+\vartheta)}{3p-10}\right)^{-\frac{1}{2}}\frac{m_a^{\frac{1}{2}}}{a}\\
<\eta\xi^{-\frac{1}{2}}\frac{m_a^{\frac{1}{2}}}{a},
\end{equation}
where
$$\xi:=8(p-2)\frac{\eta+12(p-2)^2(1+\theta)}{3p-10}.$$
We note that (\ref{boundW}) is satisfied provided we choose $\varrho>0$ small enough, thanks to assumption $(V_3)$. Thus the above analysis shows that $\lambda>0$ provided $a>0$ small enough. From (\ref{est-lambda})-(\ref{est-D}) and $(V_2)$
, we have
\begin{equation}\label{eq2.33}
 \begin{aligned}
   \lambda a^2&=\frac{6-p}{3(p-2)-4}2c_{V,a}+\frac{p-2}{3(p-2)-4}C+\frac{2(p-2)}{3(p-2)-4}D+\frac{6-2p}{3(p-2)-4}B\\&
   \leq \frac{6-p}{3(p-2)-4}(2m_a+\|V\|_\infty a^2)+\frac{p-2}{3(p-2)-4}\|V\|_\infty a^2\\
&~~~+m_a\frac{\eta-\varrho}{3(p-2)-4}+m_a\frac{\varrho}{3(p-2)-4}\le \frac{2(6-p)+\eta+8\theta}{3(p-2)-4}m_a,
    \end{aligned}
 \end{equation}
 which gives the upper bound of $\lambda$. Hence $\lambda_n\rightarrow \lambda$ along to a subsequence.
\end{proof}

\subsection{The conclusion of the proof}\label{sub3.4}
Up to now, we have constructed a bounded Palais-Smale sequence $\{v_n\}$ for $J_V$ at the level $c_{V,a}$. In the sequel, we will prove that $\{v_n\}$ admits a convergent subsequence in $H^1(\mathbb{R}^3)$.
\vskip 0.1in

Since $\{v_n\}$ is bounded in $H^1(\mathbb{R}^3)$, up to a subsequence, there exists $v\in H^1(\mathbb{R}^3)$ such that $v_n\rightharpoonup v$ in $H^1(\mathbb{R}^3)$ and $v$ is a weak solution of
\begin{equation*}
  -\Delta v+(\lambda +V(x))v+(|x|^{-1}\ast|v|^2)v=|v|^{p-2}v,~\text{in}~\mathbb{R}^{3}
\end{equation*}
with $||v||_2\leq a$. Note that for any $\psi\in H^1(\mathbb{R}^3)$, it holds
\begin{equation*}
\begin{aligned}
  \int_{\mathbb{R}^3}\nabla v_n\nabla \psi dx&+\int_{\R^3}V(x)v_n\psi dx+\int_{\mathbb{R}^3}(|x|^{-1}*v_n^2)v_n\psi dx\\&
  =-\lambda_n\int_{\mathbb{R}^3}v_n\psi dx+\int_{\mathbb{R}^3}|v_n|^{p-2}v_n\psi dx+o(1)||\psi||.
  \end{aligned}
\end{equation*}
Thus $\{v_n\}$ is also a Palais-Smale sequence for $J_{V,\lambda}$ at the level $c_{V,a}+\frac{\lambda}{2}a^2$, then by the splitting Lemma \ref{lem2.2}, we have
 \begin{equation*}
   v_n=v+\sum_{j=1}^k w^j(\cdot-y_n^j )+o(1),
 \end{equation*}
with $w^j$ ($1\leq j\leq k$) being solutions to
\begin{equation*}
   -\Delta w+\lambda w+(|x|^{-1}*|w|^2)w=|w|^{p-2}w,
 \end{equation*}
$\{y_n^j\}_{n\in\mathbb{N}}$ being sequences satisfying $|y_n^j|\rightarrow\infty$ as $n\rightarrow\infty$ and $a^2=\gamma^2+\sum\limits_{j=1}^k\rho_j^2$, where $\gamma:=||v||_2,\rho_j:=||w^j||_2$. If $k=0$, then $v_n\rightarrow v$ in $H^1(\R^3)$, thus $||v||_2=a$ and we are done. Hence we assume that $k\geq1$, namely, $ \gamma =||v||_2<a$.  We note that $||w^j||_2=\rho_j\leq a$.
\vskip 0.1in

We claim $v\neq0$. In fact, if $v=0$ and $k=1$, then $$v_n - w^1(\cdot-y_n^1)\to 0\color{black}~\text{ strongly ~in} ~H^1(\R^3),$$ $w^1(x)\geq0$ and $||v_n||_2=||w^1||_2=a$.
  As a consequence, it holds
  \begin{equation*}
  	 	\begin{aligned}
  	c_{V,a}+o(1)&=\lim_{n\rightarrow \infty}J_V(v_n)\\&=\lim_{n\rightarrow \infty} \Big(\frac{1}{2}\int_{\mathbb{R}^3}|\nabla v_n|^2dx+\frac{1}{2}\int_{\mathbb{R}^3}V(x)v_n^2dx+\frac{1}{4}B(v_n)
  	-\frac{1}{p}\int_{\mathbb{R}^3}|v_n|^pdx\Big)\\&
  =	\frac{1}{2}\int_{\mathbb{R}^3}|\nabla w^1|^2dx +\frac{1}{4}B(w^1)
  	-\frac{1}{p}\int_{\mathbb{R}^3}|w^1|^pdx+o(1)\\&
  	=J_{\infty}(w^1)+o(1).
  		\end{aligned}
  \end{equation*}
  Since $w^1$ is a solution to \eqref{eq1.7}, then $w^1\in \mathcal{V}_a$ and we must have  \(J_{\infty}(w^1)\geq m_a\). If  \(J_{\infty}(w^1)=m_a\), then by Lemma \ref{lem2.4}, it is a contradiction. On the other hand, if  \(J_{\infty}(w^1)> m_a\), then Lemma \ref{lemma-bound-mpV-level} and Theorem \ref{thm2} implies  $m_a+\frac{||V||_{\infty}a^2}{2}\geq m_a+\delta_a$,  thus we also arrive at a contradiction by assumption \((V_2)\).  If $v=0$ and $k\geq2$, then $J_{\infty}(w^j)\geq m_{a}$, where we use the fact $m_{\alpha}>m_{\beta}$ if $\alpha<\beta$. Since $J_V(v_n)\rightarrow c_{V,a}$, using (\ref{2.3}) and (\ref{eq2.9}), we have
\begin{equation*}
  2m_a\leq c_{V,a}\leq m_a+\frac{||V||_{\infty}a^2}{2},
\end{equation*}
which also contradicts to $(V_2)$. Therefore $v\neq0$.

\vskip 0.1in

We now show that \(k=0\), which yields compactness. Suppose, by
contradiction, that \(k\geq 1\). Then, by \eqref{2.3}, we have
\begin{equation*}
c_{V,a}+\frac{\lambda}{2}a^2=J_V(v)+\frac{\lambda}{2}\gamma^2+\sum_{j=1}^{k}\left(J_{\infty}(w^j)+\frac{\lambda}{2}\rho_j^2\right).
\end{equation*}
Since $J_{\infty}(w^j)\geq m_{\rho_j}$, setting $\rho:=\max\limits_{j=1,\cdots,k}\{\rho_j\}=||w||_2$, then above analysis yields that
\begin{equation*}
  c_{V,a}\geq J_{V}(v)+\sum_{j=1}^{k}m_{\rho_j}\geq  J_{V}(v)+m_{\rho}\geq J_{V}(v)+m_a.
\end{equation*}

We claim: there exist $c_*>0$ independent of $\rho$ such that $\rho\geq c_*$. Indeed, since $w$ is a solution to \eqref{limit}, then  \(F_{\infty}(w)=0\) and \(c_{V,a}\geq J_{\infty}(w) \). Then we obtain
\[
\begin{aligned}
c_{V,a}\geq J_{\infty}(w)
&=
J_{\infty}(w)
-\frac{2}{3(p-2)}F_{\infty}(w)\\
&=
\frac{3p-10}{6(p-2)}\|\nabla w\|_2^2
+
\frac{3p-8}{12(p-2)}B(w).
\end{aligned}
\]
Since \(B(w)\geq0,c_{V,a}\leq 2m_a\), thus 
\[
\|\nabla w\|^2_2\leq \frac{6(p-2)(1+\theta)}{3p-10}m_a.
\]

On the other hand, from \(F(w)=0\) and \(B(w)\geq0\),
\[
\|\nabla w\|_2^2
\leq
\frac{3(p-2)}{2p}\|w\|_p^p.
\]
Using the Gagliardo--Nirenberg inequality and \(\|w\|_2=\rho\leq a\), 
\[
\frac{3(p-2)}{2p}\|w\|_p^p
\leq
\frac{3(p-2)}{2p}C(3,p)^pa^{\frac{6-p}{2}}\|\nabla w\|_2^{\frac{3(p-2)}{2}},
\]
where $C(3,p)$ is the Gagliardo-Nirenberg constant in dimension $N=3$. Hence
\[
\|\nabla w\|_2^2
\leq
\frac{3(p-2)}{2p}C(3,p)^pa^{\frac{6-p}{2}}\|\nabla w\|_2^{\frac{3(p-2)}{2}}.
\]
Since \(p>\frac{10}{3}\), we have
\[
\frac{3(p-2)}{2}>2.
\]
Thus \(\|\nabla w\|_2\) is uniformly bounded away from zero:
\[
\|\nabla w\|_2\geq \left(\frac{2p}{3(p-2)C(3,p)^p}\right)^{\frac{2}{3p-10}}a^{-\frac{6-p}{3p-10}}>0,
\]
where $c=c(a,p)$ independent of $\rho$.
Finally,
\[
\|w\|_p^p
\geq
\frac{2p}{3(p-2)}\|\nabla w\|_2^2
\geq \left(\frac{2p}{3p-10}\right)^{\frac{3(p-2)}{3p-10}}C(3,p)^{-\frac{4p}{3p-10}}a^{-2\frac{6-p}{3p-10}}>0
\]
and $c'=c'(a,p)$ also independent of $\rho$.  Using the Gagliardo--Nirenberg inequality again,  
\[
\|w\|_p^p\leq 
C(3,p)^p||w||_2^{\frac{6-p}{2}}\|\nabla w\|_2^{\frac{3(p-2)}{2}},
\]
that is 
\begin{equation}\label{def-c*p}
||w||_2\geq \left(\frac{\|w\|_p^p}{C(3,p)^p\|\nabla w\|_2^{\frac{3(p-2)}{2}}}\right)^{^{\frac{2}{6-p}}}\ge c_*\frac{a^{-4/(3p-10)}}{m_a^{\frac{3(p-2)}{2(6-p)}}},
\end{equation}
where $c_*$  can be computed in terms of $p,\theta$ but independent on $\rho.$
\vskip 0.1in

\color{black}
Since $v\in H^1(\mathbb{R}^3)$ is a weak solution to (\ref{p}) and $p\in(4,6)$, we have
\begin{equation}
\label{J_Vlambda(v)}
J_{V,\lambda}(v)=\max _{t\geq0}J_{V,\lambda}(tv).
\end{equation}
We now prove that the weak limit \(v\) belongs to \(S_a\). By Appendix, there is $0<t_*\leq 1$ such that $\max\limits _{t\in[0,\infty)}J_{\infty,\lambda}(tv)= J_{\infty,\lambda}(t_*v)$ and $t_*v\in \mathcal{N}_{\lambda}$ ($\mathcal{N}_{\lambda}$ is the Nehari manifold defined in \eqref{a.2}). Furthermore, $
J_{\infty,\lambda}(t_*v)\geq c_\lambda,$
where $c_\lambda$ is the least energy  of $J_{\infty,\lambda}$
on $\mathcal{N}_\lambda$ (see \eqref{a.3}), attained at $w\in\mathcal{N}_\lambda$. Then 
\begin{equation}
 \begin{aligned}
  (1+\theta)m_a&>m_a+\frac{1}{2}||V||_{\infty}a^2\geq c_{V,a}\geq m_{\rho}+J_V(v)\\&=m_{\rho}+J_{V,\lambda}(v)-\frac{\lambda}{2}\gamma^2\\&
\geq \color{black}m_{\rho}+\max _{t\in[0,\infty)}J_{V,\lambda}(tv)-\frac{\lambda}{2}(a^2-\rho^2)\\&
\geq m_{\rho}+\max _{t\in[0,\infty)}J_{\infty,\lambda}(tv)-\frac{\lambda}{2}(a^2-\rho^2)\\&
 = m_{\rho}+J_{\infty,\lambda}(t_*v)-\frac{\lambda}{2}(a^2-\rho^2)\\&
\geq m_{\rho}+c_{\lambda}-\frac{\lambda}{2}(a^2-\rho^2)\\&
\geq m_{\rho}+m_{\beta}+\frac{\lambda}{2}(\rho^2+\beta^2-a^2),
    \end{aligned}
 \end{equation}
where $\beta:=||w||_2$ and   $c_{\lambda}=J_\infty(w)+\frac{\lambda}{2}\beta^2\geq m_{\beta}$ (see \eqref{a.4}). We consider two cases: if $\beta\leq a$, then by Remark \ref{rem1.1}, we have $m_{\rho},m_{\beta}\geq m_a$. Then together with (\ref{eq2.33}), one has
\begin{equation*}
 1+\theta\geq 2-\frac{2(6-p)+\eta+8\theta}{2(3p-10)}(1-\frac{\rho^2}{a^2}-\frac{\beta^2}{a^2})>2-\frac{2(6-p)+\eta+8\theta}{2(3p-10)},
 \end{equation*}
which yields that $\theta>\frac{8(p-4)-\eta}{6(p-2)}>0$ due to the choice of   $\eta$ and $p>4$, which contradicts to our assumption $(V_2)$. On the other hand, if $\beta>a,$ then the above inequality gives
\[
\begin{aligned}
 m_a+\frac{1}{2}||V||_{\infty}a^2&\geq m_{\rho}+ m_{\beta}+\frac{\lambda}{2}(\rho^2+\beta^2-a^2)\\&
 \geq m_{a}+ m_{\beta}+\frac{\lambda}{2}\rho^2
\end{aligned}
\]
which implies
\[
 ||V||_{\infty}a^2\geq   \lambda \rho^2.
\]
Define
\begin{equation}\label{cp}
    c^*:=\frac{6-p}{3p-10}c_*^2,
\end{equation}
where $c_*$ is given in \eqref{def-c*p}.
By   the lower bounds for $\lambda$ and $\rho$,  one has
\[
 ||V||_{\infty}a^2\geq c^2_*\frac{6-p}{3p-10} \frac{m_a}{a^2} \frac{a^{-\frac{8}{3p-10}}}{m_a^{\frac{3(p-2)}{6-p}}} =c^*\frac{m_a^{\frac{4(3-p)}{6-p}}}
{a^{\frac{6(3p-8)}{3p-10}}},
\] which also contradicts to $(V_2)$.
\color{black}
Therefore, $k=0$ and along a subsequence, one has
\begin{center}
$v_n\rightarrow v$ in $H^1(\mathbb{R}^3)$ and $||v||_2=a$.
\end{center}

\color{black}

\section{The proof of Theorem \ref{th1.1}}\label{sec4}

The proof is very similar to the case $(V_1)-(V_3)$. The only differences are in the proofs of Lemmas \ref{lem2.5}, \ref{lemma-bound-mpV-level} and \ref{lem2.7}. The proof of Lemma \ref{lem2.5} is very similar to the proof of \cite[Proposition 3.6]{bm}, we omit the details.
\begin{proof}[Proof of Lemma \ref{lemma-bound-mpV-level} if $(V_4)-(V_6)$ hold]
In this case we have
\begin{equation}\notag
\begin{aligned}
C_{V,a}&\le \max_{s\in\mathbb{R}}J_V(s\ast u_a)\le \max_{s\in\mathbb{R}}(J_\infty(s\ast u_a)+\frac{1}{2}||V||_{3/2}||u_a||^2_6)\\
&=\max_{t>0}\left(\frac{t^2}{2}(||\nabla u_a||_2^2+||V||_{3/2}||u_a||^2_6)+\frac{t}{4}B(u_a)-\frac{t^{\frac{3(p-2)}{2}}}{p}||u_a||^p_p\right).
\end{aligned}
\end{equation}
Setting $$f(t):=\frac{t^2}{2}(||\nabla u_a||_2^2+||V||_{3/2}||u_a||^2_6)+\frac{t}{4}B(u_a)-\frac{t^{\frac{3(p-2)}{2}}}{p}||u_a||^p_p,$$ and differentiating $3$ times we have
\begin{equation}\notag
\begin{aligned}
f'(t)&=t(||\nabla u_a||_2^2+||V||_{3/2}||u_a||^2_6)+\frac{1}{4}B(u_a)-\frac{3(p-2)}{2p}t^{\frac{3p-8}{2}}||u_a||^p_p,\\
f''(t)&=||\nabla u_a||_2^2+||V||_{3/2}||u_a||^2_6-\frac{3(p-2)(3p-8)}{4p}t^{\frac{3p-10}{2}}||u_a||^p_p,\\
f'''(t)&=-\frac{3(p-2)(3p-8)(3p-10)}{8p}t^{\frac{3p-12}{2}}||u_a||^p_p<0
\end{aligned}
\end{equation}
for $t\in (0,\infty)$, hence one can check that there exists a unique $t_0>0$ such that $f'(t_0)=0$, $f'(t)>0$ for $t\in[0,t_0)$ and $f'(t)<0$ for $t\in (t_0,\infty)$, so that $t_0$ is a maximum point for $f$.\\

We recall that the following relations hold
\begin{equation}
\label{energy}
||\nabla u_a||_2^2+\frac{1}{2}B(u_a)-\frac{2}{p}||u_a||^p_p=2 m_a,
\end{equation}
\begin{equation}
\label{nabla}
||\nabla u_a||_2^2+B(u_a)-||u_a||^p_p=-\lambda_a a^2,
\end{equation}
\begin{equation}
\label{Pohozaev}
||\nabla u_a||_2^2+\frac{2}{4}B(u_a)-\frac{3(p-2)}{2p}||u_a||^p_p=0.
\end{equation}
Furthermore, using once again the Pohozaev identity (\ref{Pohozaev}), we have
$$f'(1)=||\nabla u_a||_2^2+||V||_{3/2}||u_a||^2_6+\frac{1}{4}B(u_a)-\frac{3(p-2)}{2p}||u_a||^p_p=||V||_{3/2}||u_a||^2_6>0,$$
which yields that $t_0>1$.
\vskip 0.1in

Using (\ref{nabla}) and the Pohozaev identity (\ref{Pohozaev}), we have $$m_a=\frac{3p-10}{4p}||u_a||_p^p+\frac{1}{8}B(u_a).$$
As a consequence, since $f'(t_0)=0$, $t_0>1$ and $\frac{3(p-2)}{2}>1$, we can see that
$$f(t_0)=\frac{3p-10}{4p}t_0^{\frac{3(p-2)}{2}}||u_a||_p^p+\frac{t_0}{8}B(u_a)<t_0^{\frac{3(p-2)}{2}}
\left(\frac{3p-10}{4p}||u_a||_p^p+\frac{1}{8}B(u_a)\right)=t_0^{\frac{3(p-2)}{2}} m_a,$$
so that the proof is concluded if we can show that $t_0^{\frac{3(p-2)}{2}}<1+\theta$. In order to do so, we note that, once again by the Pohozaev identity (\ref{Pohozaev}) and the fact that $t_0>1$, we have
\begin{equation}\notag
\begin{aligned}
\frac{3(p-2)}{2p}||u_a||_p^p t_0^{\frac{3p-8}{2}}&=\frac{1}{4}B(u_a)+t_0(||\nabla u_a||^2_2+||V||_{3/2}||u_a||^2_6)\\
&< t_0\left(\frac{1}{4}B(u_a)+||\nabla u_a||^2_2+||V||_{3/2}||u_a||^2_6\right)\\
&=t_0\left(\frac{3(p-2)}{2p}||u_a||_p^p+||V||_{3/2}||u_a||^2_6\right),
\end{aligned}
\end{equation}
so that
$$t_0^{\frac{3(p-2)}{2}}<\left(1+\frac{2p}{3(p-2)}\frac{||V||_{3/2}||u_a||^2_6}{||u_a||^p_p}\right)^{\frac{3(p-2)}{3p-10}}
\le 1+\theta$$
provided
\begin{equation}
\label{est-V-a}
||V||_{3/2}\le\frac{||u_a||^p_p}{||u_a||^2_6}\frac{3(p-2)}{2p}((1+\theta)^{\frac{3p-10}{3(p-2)}}-1).
\end{equation}
Now we show a lower bound for $\frac{||u_a||^p_p}{||u_a||^2_6}$ which is independent of $a$. Solving the system given by equations (\ref{energy}), (\ref{nabla}) and (\ref{Pohozaev}), we have the explicit expressions
\begin{equation}
\begin{aligned}
||\nabla u_a||_2^2&=\frac{3p-8}{4(p-3)}\lambda_a a^2+\frac{5p-12}{2(p-3)}m_a,\\
B(u_a)&=\frac{3p-10}{2(p-3)}\lambda_a a^2+\frac{6-p}{p-3}m_a,\\
||u_a||_p^p&=\frac{p}{4(p-3)}\lambda_a a^2+\frac{3p}{2(p-3)}m_a.
\end{aligned}
\end{equation}
As a consequence, we have the lower bound
$$\frac{||u_a||^p_p}{||u_a||^2_6}\ge\frac{p(\lambda_a a^2+6 m_a)}{(3p-8)\lambda_a a^2+(10p-24)m_a}>\frac{p}{3p-8},$$
so that (\ref{est-V-a}) is fulfilled under assumption $(V_6)$.
\end{proof}
\begin{proof}[Proof of Lemma \ref{lem2.7} if $(V_4)-(V_6)$ hold]
The proof is similar to the case $(V_1)-(V_3)$ with some differences. First we note that by (\ref{eq2.20}) we have
$$(3p-10)A_n\le 6(p-2)C_{V,a}+4|D_n|\le 6(p-2)(1+\theta)m_a+4S^{-\frac{1}{2}} ||W||_3 A_n+o(1),$$
so that $$A_n\le\frac{6(p-2)(1+\theta)m_a}{3p-10-4S^{-\frac{1}{2}} ||W||_3}+o(1)$$
is bounded provided
\begin{equation}
\label{flame-1}
4S^{-\frac{1}{2}}||W||_3<3p-10.
\end{equation}
We need to prove that $\lambda>0$. Using (\ref{est-lambda}) and the fact that $C_{V,a}>m_a$, we can see that
$$(3p-10)\lambda a^2>2(6-p)m_a+(p-2)C+2(p-2)D+(6-2p)B,$$
thus $\lambda>\frac{6-p}{3p-10}\frac{m_a}{a^2}$ provided we prove that, for any $\rho>0$ small, there exists $a^\ast>0$ such that
\begin{equation}
\label{cond-D-B}
2(p-2)|D|\le (\eta-\rho) m_a\qquad\text{and}\qquad |6-2p|B\le \rho m_a
\end{equation}
for $a\in(0,a^\ast)$. The first inequality in (\ref{cond-D-B}) is true if
\begin{equation}\notag
2(p-2)|D|\le 2(p-2) S^{-\frac{1}{2}}||W||_3 A\le 2(p-2) S^{-\frac{1}{2}}||W||_3\frac{6(p-2)(1+\theta)m_a}{3p-10-4S^{-\frac{1}{2}} ||W||_3}\le  (\eta-\rho) m_a,
\end{equation}
which holds if we require that
\begin{equation}
\label{flame-2}
\left(1+\frac{3(p-2)^2(1+\theta)}{\eta}\right)4 S^{-\frac{1}{2}}||W||_3<3p-10.
\end{equation}
The second inequality in (\ref{cond-D-B}) is fulfilled in view of (\ref{est-B}).\\

Finally, we need the upper bound $\lambda<\frac{2(6-p)+\eta+8\theta}{3p-10}\frac{m_a}{a^2}$ to be satisfied. For this purpose, we use once again (\ref{est-lambda}) to assert that
\begin{equation}\notag
\begin{aligned}
(3p-10)\lambda a^2&\le(6-p)(1+\theta)m_a+(p-2)S^{-1}||V||_{3/2}A+(\eta-\rho)m_a+\rho m_a\\
&\le(6-p)(1+\theta)m_a+(p-2)S^{-1}||V||_{3/2}\frac{6(p-2)(1+\theta)m_a}{3p-10-4S^{-\frac{1}{2}} ||W||_3}+\eta m_a\\
&<(\eta+8\theta+2(6-p))m_a
\end{aligned}
\end{equation}
provided
\begin{equation}
\label{flame-3}
3(p-2)\frac{1+\theta}{\theta}S^{-1}||V||_{3/2}+4S^{-\frac{1}{2}}||W||_3<3p-10.
\end{equation}
We note that (\ref{flame-1}), (\ref{flame-2}) and (\ref{flame-3}) are satisfied if $(V_5)$ holds.
\end{proof}

\section{Proof of Theorem \ref{thm1.5} and \ref{thm1.6}}\label{sec5}

\noindent\textbf{Proof of Theorem \ref{thm1.5} and \ref{thm1.6}.}\quad 
In fact, when the potential $V$ is radial, the arguments used
in the proofs of Lemmas \ref{lem2.3}--\ref{lem2.7} remain
unchanged. Consequently, it is possible to establish the existence of a
bounded sequence $\{v_n\}\subset H_r^1(\mathbb{R}^3)$ such that
\[
J_V(v_n)\to c_{V,a},
\qquad
\nabla_{S_a\cap H_r^1(\mathbb{R}^3)}J_V(v_n)\to 0,
\]
and the associated Lagrange multipliers
\[
\lambda_n:=-\frac{DJ_V(v_n)[v_n]}{a^2}
\]
admit a subsequence converging to some $\lambda>0$.
\vskip 0.1in

Passing to a subsequence if necessary, we may assume that
\[
v_n\rightharpoonup v
\quad\text{ in~ ~}H^1(\mathbb{R}^3)
\]
for some $v\in H_r^1(\mathbb{R}^3)$, with
\[
\|v\|_2\leq a.
\]
Moreover, $v$ is a weak solution of
\[
-\Delta v+(V(x)+\lambda)v+\Phi[v]v
=|v|^{p-2}v
\quad\text{in ~~}\mathbb{R}^3,
\]
where
\[
\Phi[u]:=|x|^{-1}*u^2.
\]

By \cite[Lemma 2.1]{R2006}, we have
\[
\Phi[v_n]\to\Phi[v]
\quad\text{ in ~~}D_r^{1,2}(\mathbb{R}^3),
\]
and
\[
\int_{\mathbb{R}^3}\Phi[v_n]v_n^2\,dx
\to
\int_{\mathbb{R}^3}\Phi[v]v^2\,dx.
\]

On the other hand, since the embedding
\[
H_r^1(\mathbb{R}^3)
\hookrightarrow L^q(\mathbb{R}^3),
\quad q\in(2,2^*),
\]
is compact, we obtain
\[
v_n\to v
\quad\text{strongly~ in~ }L^q(\mathbb{R}^3).
\]

Consequently, using $\lambda>0$, we can write
\[
\begin{aligned}
v_n={}&(-\Delta+V+\lambda)^{-1}
\Bigl(
|v_n|^{p-2}v_n
-\Phi[v_n]v_n
+(\lambda-\lambda_n)v_n
\Bigr)
\to v
\end{aligned}
\]
strongly in $H_r^1(\mathbb{R}^3)$. In particular, $v\in S_a\cap H_r^1(\mathbb{R}^3)$ is a radial normalized solution of \eqref{p}.

\hfill$\square$

\color{black}
~\\
\color{black}\noindent{\bf Declarations of interest}
\vskip 0.1in

The authors have no interest to declare.

~\\
\color{black}\noindent{\bf Acknowledgment}
\vskip 0.1in

We warmly thank the unknown referee for his/her very useful remarks on 
this manuscript.

  \appendix

\section*{Appendix}
 
\noindent \textbf{A1: Nehari manifold}
\vskip 0.1in

Define the fiber maps
\[
g_V(t):=J_{V,\lambda}(tv),\qquad
g_\infty(t):=J_{\infty,\lambda}(tv),
\qquad t\geq0,
\]
where
\[
\begin{aligned}
J_{V,\lambda}(u)
={}&\frac12 A(u)+\frac12 P_V(u)
+\frac{\lambda}{2}D(u)
+\frac14 B(u)-\frac1p C(u),
\end{aligned}
\]
with
\[
P_V(u):=\int_{\mathbb R^3}V(x)|u|^2\,dx,
\]
and
\[
J_{\infty,\lambda}(u)
=\frac12 A(u)+\frac{\lambda}{2}D(u)
+\frac14 B(u)-\frac1p C(u).
\]

We claim that if \(t=1\) is the unique positive critical point of \(g_V\), then the unique positive critical point \(t_*\) of \(g_\infty\) satisfies
\[
t_*\leq1.
\]

Indeed, by the homogeneity properties of \(A,D,B\), and \(C\), we have
\[
\begin{aligned}
g_V(t)
={}&\frac{t^2}{2}
\bigl(A(v)+\lambda D(v)+P_V(v)\bigr)
+\frac{t^4}{4}B(v)
-\frac{t^p}{p}C(v),
\end{aligned}
\]
and
\[
g_\infty(t)
=\frac{t^2}{2}
\bigl(A(v)+\lambda D(v)\bigr)
+\frac{t^4}{4}B(v)
-\frac{t^p}{p}C(v).
\]
Consequently,
\[
g_V(t)=g_\infty(t)+\frac{t^2}{2}P_V(v).
\]
Differentiating with respect to \(t\), we obtain
\[
g_V'(t)=g_\infty'(t)+tP_V(v).
\]

Since \(V\geq0\), we have \(P_V(v)\geq0\). Moreover,
\[
g_\infty'(t)
=t\bigl(A(v)+\lambda D(v)\bigr)
+t^3B(v)-t^{p-1}C(v).
\]
For \(t>0\), it follows that
\[
\frac{g_\infty'(t)}{t^3}
=
\frac{A(v)+\lambda D(v)}{t^2}
+B(v)-t^{p-4}C(v).
\]
Since \(v\neq0\), the right-hand side is strictly decreasing on \((0,+\infty)\), tends to \(+\infty\) as \(t\to0^+\), and tends to \(-\infty\) as \(t\to+\infty\). Thus, \(g_\infty\) has a unique positive critical point \(t_*\), which is its unique global maximum point. The same argument applies to \(g_V\).
\vskip 0.1in

By the assumption that \(t=1\) is the unique positive critical point of \(g_V\), we have
\[
0=g_V'(1)=g_\infty'(1)+P_V(v).
\]
Therefore,
\[
g_\infty'(1)=-P_V(v)\leq0.
\]
Recalling that \(g_\infty'(t)>0\) for \(t\in(0,t_*)\) and \(g_\infty'(t)<0\) for \(t\in(t_*,+\infty)\), we conclude that
\begin{equation}\label{a.1}
    t_*\leq1\tag{A.1}. 
\end{equation}
This proves the claim and one can see $t_*v\in \mathcal{N}_{\lambda}$.

\vskip 0.1in

\noindent \textbf{A2: Least energy and constraint least energy}
\vskip 0.1in

Assume that \(p\in(4,6)\), \(\lambda>0\), and \(V\geq0\). For \(v\in H^1(\mathbb R^3)\setminus\{0\}\), consider
\[
-\Delta u+\lambda u+\bigl(|x|^{-1}*|u|^2\bigr)u
=|u|^{p-2}u
\quad\text{in ~~}\mathbb R^3.
\]
Set
\[
A(u):=\int_{\mathbb R^3}|\nabla u|^2\,dx,\qquad
D(u):=\int_{\mathbb R^3}|u|^2\,dx,
\]
\[
B(u):=
\iint_{\mathbb R^3\times\mathbb R^3}
\frac{|u(x)|^2|u(y)|^2}{|x-y|}\,dx\,dy,
\qquad
C(u):=\int_{\mathbb R^3}|u|^p\,dx.
\]
Define the Nehari manifold
\begin{equation} 
\label{a.2}
    \mathcal{N}_{\lambda}:=\{u\in H^1(\R^3): A(u)+\lambda D(u)+B(u)=C(u)\}\tag{A.2}.
\end{equation}
By \cite{aa}, the infimum defined by
\begin{equation}\label{a.3}
  c_{\lambda}:=\inf_{\mathcal{N}_{\lambda}}J_{\infty,\lambda}(u)\tag{A.3}
\end{equation}
is attained by $w\in \mathcal{N}_{\lambda}$. Moreover, the Pohozaev identity gives
\[
\frac12A(w)+\frac32\lambda D(w)+\frac54B(w)
=\frac3pC(w). 
\]
Therefore,  we deduce that
\[ 
A(w)+\frac14B(w)-\frac{3(p-2)}{2p}C(w)=0. 
\]
Let  $\beta:=\|w\|_2$, we have
\[
w\in\mathcal V_{\beta}\quad\text{and}\quad c_{\lambda}=J_\infty(w)+\frac{\lambda}{2}\beta^2.
\]
Consequently,  
we obtain
\begin{equation}\label{a.4}
  J_\infty(w)\geq m_{\beta}\tag{A.4}.
\end{equation}

\end{document}